\documentclass[12pt]{article}
\usepackage[letterpaper,margin=0.92in,headheight=15pt]{geometry}
\usepackage[T1]{fontenc}
\usepackage{lmodern,amsmath,amsthm,amssymb,booktabs,microtype,fancyhdr}
\usepackage{tabularx}
\usepackage{color}
\definecolor{revisionblue}{rgb}{0.02,0.18,0.64}

\definecolor{reviewgreen}{rgb}{0.0,0.37,0.24}

\usepackage[hidelinks]{hyperref}
\usepackage{bookmark}
\hypersetup{pdftitle={Thirteen limit cycles around a single singular point 
in a planar cubic polynomial system}}
\newcommand{\tr}{^{\mathsf T}}
\newcommand{\dd}{\mathrm d}
\newcommand{\m}{\boldsymbol{\mu}}
\newcommand{\av}[1]{\left\langle #1\right\rangle}
\newcommand{\lead}[1]{\par\medskip\noindent\textit{#1.}\enspace\ignorespaces}

\newtheorem{theorem}{Theorem}
\newtheorem{proposition}{Proposition}
\newtheorem{lemma}{Lemma}
\theoremstyle{remark}
\newtheorem*{remark}{Remark}
\newcommand{\proofstep}[2]{\par\medskip\noindent
  \textit{Step #1. #2.}\enspace\ignorespaces}
\allowdisplaybreaks[1]
\title{\LARGE\bfseries Thirteen limit cycles around a single singular point
in a planar cubic polynomial system}
\author{\begin{tabular}{@{}c@{}}
Feng Li\textsuperscript{1}\qquad  Yun Tian\textsuperscript{2} \qquad 
Pei Yu\textsuperscript{3}%
\thanks{Corresponding author (\nolinkurl{pyu@uwo.ca}).
E-mail addresses:  \nolinkurl{lfeng@lyu.edu.cn} (F. Li), 
\nolinkurl{ytian22@shnu.edu.cn} (Y. Tian).}\\[0.45em]
{\small\normalfont\textsuperscript{1} School of Mathematics and Statistics, 
Linyi University, Linyi, 276005, China}\\[0.12em]
{\small\normalfont\textsuperscript{2} Department of Mathematics, 
Shanghai Normal University, Shanghai 200234, China}\\[0.12em]
{\small\normalfont\textsuperscript{3} Department of Mathematics, 
Western University, London, N6A 5B7, Canada}
\end{tabular}}
\date{}

\newcommand{\mcoef}[3]{#2&\texttt{#3}\\}
\newcommand{\mrat}[4]{#2&\texttt{#3}&\texttt{#4}\\}
\newcommand{\msect}[2]{\par\medskip\phantomsection\label{mel:#1}%
 \addcontentsline{toc}{subsection}{\melnum#1. #2}%
 \noindent{\large\bfseries\melnum#1.\enspace #2}\par\smallskip}
\newcommand{\focussect}[2]{\par\medskip\phantomsection\label{focus:#1}%
 \addcontentsline{toc}{subsection}{\focnum#1. #2}%
 \noindent{\large\bfseries\focnum#1.\enspace #2}\par\smallskip}
\newcommand{\majorpart}[2]{\par\noindent\phantomsection\label{#1}%
 \addcontentsline{toc}{section}{#2}%
 \noindent{\Large\bfseries #2\par}\smallskip}
\newcommand{\apptypesize}{%
 \fontsize{11.5}{14.35}\selectfont
 \setlength{\parskip}{2.7pt}\setlength{\parindent}{1.25em}%
 \setlength{\abovedisplayskip}{6pt}\setlength{\belowdisplayskip}{6pt}%
 \setlength{\abovedisplayshortskip}{2pt}\setlength{\belowdisplayshortskip}{4pt}%
 \renewcommand{\arraystretch}{1.13}\raggedbottom}

\newcommand{\melnum}{A.}
\newcommand{\focnum}{B.}
\newcommand{\opt}[1]{\texttt{-{}-#1}}
\newcommand{\cmd}[1]{\par\smallskip\noindent\hspace*{1em}{\small\ttfamily #1}\par\smallskip}
\begin{document}
\maketitle
\vspace{-1.6em}
\thispagestyle{plain}
\setlength{\abovedisplayskip}{7pt}
\setlength{\belowdisplayskip}{7pt}
\setlength{\abovedisplayshortskip}{4pt}
\setlength{\belowdisplayshortskip}{5pt}
\begin{abstract}
In this paper, we investigate the bifurcation of small-amplitude limit
cycles from a single singular point in a planar cubic polynomial system.
For a one-parameter family of cubic Darboux integrable systems, we first
prove that twelve is the sharp local upper bound for the number of
isolated positive zeros of the first nonvanishing Melnikov function of
arbitrary order. We then show how to use the result of twelve limit
cycles to determine the initial values for solving the nonlinear focus
value equations. By computing the focus values and applying interval
arithmetic, we prove the existence of a weak focus of order thirteen
and the nonsingularity of the corresponding Jacobian matrix. Further,
we prove that thirteen small-amplitude limit cycles can bifurcate from
this weak focus and that its local cyclicity is exactly thirteen.
Thus, $M(3)\geq13$.
\end{abstract}


\section{Introduction}
The second part of Hilbert's sixteenth problem, posed in 1900, concerns 
the maximal number and possible configurations of limit cycles of 
planar polynomial differential systems of a given degree~\cite{hilbert}. 
Since the pioneering work of Poincar\'e on the qualitative theory of 
differential equations, the study of limit cycles has become a central 
topic in dynamical systems.
\'Ecalle and Ilyashenko independently announced proofs 
of Dulac’s finiteness conjecture that, for any fixed set of coefficients, 
a planar polynomial differential system has only finitely many limit cycles.
Nevertheless, the existence of a uniform upper bound depending solely 
on the degree remains open~\cite{ilyashenko}. For a comprehensive 
historical survey, we refer to Li~\cite{jli03}.

Consider a general planar polynomial differential system
\begin{equation*}
\dot x=P_n(x,y),\qquad \dot y=Q_n(x,y),
\end{equation*}
where $P_n$ and $Q_n$ are real polynomials of degree at most $n$. 
Let $H(n)$ denote the supremum of the number of limit cycles of such 
systems, and let $M(n)$ denote the supremum of the number of 
small-amplitude limit cycles bifurcating from a single elementary 
center or weak focus under polynomial perturbations of degree at most $n$. 
Clearly, $M(n)\leq H(n)$, but an improvement in the lower bound 
for $H(n)$ does not necessarily improve that for $M(n)$.

For quadratic polynomial systems, Bautin established the classical 
result $M(2)=3$~\cite{bautin}. For cubic systems, both the global and local 
problems are considerably more complicated. Li, Liu and Yang~\cite{lly} 
obtained thirteen limit cycles in five period annuli by counting zeros 
of Abelian integrals. Yang, Han, Li and Yu~\cite{yhly} gave explicit 
sufficient conditions for thirteen cycles in an equivalent cubic system. 
Liu and Li~\cite{ll14} obtained six small cycles around each of two 
symmetric foci and an outer cycle surrounding both groups. Obtaining 
a large number of small-amplitude limit cycles surrounding a single 
singular point presents a different mathematical challenge.

The investigation of local cyclicity in cubic polynomial systems has 
been mainly concerned with the construction and unfolding of high-order 
weak foci and the perturbation of integrable systems possessing elementary 
centers. Following earlier constructions with six and seven small-amplitude 
limit cycles, James and Lloyd~\cite{lloyd} obtained eight small-amplitude 
limit cycles from a weak focus and conjectured that eight was the maximum. 
This conjecture was subsequently disproved by Yu and Corless~\cite{yc09}, 
who obtained nine small-amplitude limit cycles from a weak focus. 
Chen {\it et al.}~\cite{chen13} applied regular chain theory 
and modular computations to the same cubic system, providing a rigorous 
proof of the existence of nine small-amplitude limit cycles and determining 
all real parameter solutions yielding these limit cycles.
Lloyd and Pearson~\cite{lp12} obtained another cubic system 
with nine small-amplitude limit cycles through exact algebraic computations.

In the second direction, Christopher~\cite{christopher}, using the 
linear parts of the focal quantities with respect to perturbation parameters, 
established the existence of eleven small-amplitude limit cycles in a cubic 
Darboux integrable family. Bondar and Sadovskii~\cite{bs08} subsequently 
obtained eleven small-amplitude limit cycles by perturbing another family 
of cubic integrable systems, explicitly establishing the nonsingularity 
of the associated focal Jacobian and applying the implicit function theorem.

Yu and Tian~\cite{yu14} investigated the bifurcation of small-amplitude 
limit cycles from a one-parameter family of cubic Darboux integrable systems. 
By combining focus-value computations with perturbation analysis and 
allowing the parameter of the unperturbed integrable system to vary, 
they obtained twelve small-amplitude limit cycles around a single singular 
point. Further developments in higher-order Melnikov analysis of cubic 
integrable systems were presented by Tian and Yu~\cite{tian18}. Gin\'e, 
Gouveia and Torregrosa~\cite{ggt} investigated the local cyclicity of 
families of centers and developed constructions yielding twelve 
small-amplitude limit cycles. Torregrosa~\cite{torregrosa} presented 
further cubic families exhibiting twelve small-amplitude limit cycles at 
exceptional parameter values. Whether thirteen small-amplitude limit 
cycles can bifurcate from a single singular point has been an open problem. 
In fact, Conjecture~1.2 of~\cite{ggt} predicts $M(3)=12$.

Two principal approaches to local cyclicity are the focus-value method and 
the Melnikov function method. The former computes Poincar\'e--Lyapunov 
constants or equivalent focal quantities, whereas the latter investigates 
zeros of the leading nonvanishing term in the perturbation expansion of 
the displacement function. Tian and Yu~\cite{ty16} combined these two 
methods to obtain ten small-amplitude limit cycles under cubic perturbations 
of a quadratic Hamiltonian system. The relationship between higher-order 
focus values and higher-order Melnikov functions was investigated 
by Tian and Yu~\cite{tian18}.

For an analytic perturbation of an integrable system, the displacement
function can be expanded as
\begin{equation}\label{Eqn1}
D(h,\varepsilon)=\sum_{k\ge1}\varepsilon^k\mathcal M_k(h),
\end{equation}
where $h$ parametrizes the periodic orbits of the unperturbed system
and $\varepsilon$ is a small perturbation parameter. In applying the
classical Melnikov function method, one seeks the conditions under which
$\mathcal M_1(h)\equiv\cdots\equiv\mathcal M_{k-1}(h)\equiv0$ and then
determines the number of isolated zeros of $\mathcal M_k(h)$, where
$\mathcal M_k(h)\not\equiv0$. A natural question is whether more than
twelve small-amplitude limit cycles can be obtained by increasing $k$
for the cubic system considered in~\cite{yu14}.

The first objective of this paper is to answer this question. We show
that, after a reduction of the perturbation coefficients, the first
nonvanishing Melnikov function of any finite order can be obtained
from a first-order Melnikov function. Further, we prove that the upper
bound of twelve is sharp for this family.

Our second objective is to show how to use the result of twelve limit
cycles to obtain thirteen limit cycles. In fact, the calculation
in~\cite{yu14} yields three values of the parameter $a^2$ of the
unperturbed system. For each of these values, 
the perturbation coefficients can be
chosen such that the first eleven first-order focus values vanish,
while the twelfth one does not vanish.
In order to obtain thirteen limit cycles, we consider the coefficients
of the perturbed system as independent parameters and compute the
focus values of the resulting cubic system. The main difficulty is
to find a nontrivial initial point for solving the twelve nonlinear
equations. We will show that the above three values of $a^2$, together
with the linear and quadratic terms of the focus values, can be used
to determine such initial points.

The main result of this paper is given in the following theorem.

\begin{theorem}\label{thm:main}
There exists a planar cubic polynomial system having a weak focus of
order thirteen at the origin. Its local cyclicity in the full cubic
class is thirteen. In particular, $M(3)\geq13$.
\end{theorem}

The proof of Theorem~\ref{thm:main} is given in
Section~\ref{sec:proof}.

For convenience, we state the following well-known result on
the bifurcation of limit cycles from a weak focus. A short proof is
included to specify the conditions to be verified in the following
computation.

Consider an analytic system of the form
\begin{equation}\label{Eqn2}
\dot x=\lambda x+y+O(|(x,y)|^2),\qquad \dot y=-x+\lambda y+O(|(x,y)|^2),
\end{equation}
where the nonlinear terms depend analytically on $\lambda$ and
$\boldsymbol\mu$. Let $v_1,v_2,\ldots$ denote the focus values at
$\lambda=0$.

\begin{lemma}\label{Lem1}
Suppose that, for $\lambda=0$ and $\boldsymbol\mu=\boldsymbol\mu_0$,
the origin of system~\eqref{Eqn2} is a weak focus of order $k$,
i.e.,
\begin{equation}\label{Eqn3}
 v_1=v_2=\cdots=v_{k-1}=0,\qquad v_k\ne0 .
\end{equation}
If $\lambda$ is an independent parameter and
\begin{equation}\label{Eqn4}
 \left.\operatorname{rank}
 \frac{\partial(v_1,\ldots,v_{k-1})}{\partial\boldsymbol\mu}
 \right|_{\boldsymbol\mu=\boldsymbol\mu_0}=k-1,
\end{equation}
then $k$ small-amplitude hyperbolic limit cycles can bifurcate from
the origin by suitably perturbing the parameters.
\end{lemma}

\begin{proof}[Proof of Lemma~\ref{Lem1}]
Let $R^2=x^2+y^2$ and $\mathcal L=y\partial_x-x\partial_y$.
By the conventional computation of focus values, we obtain 
a polynomial $H=R^2+O(R^3)$ such that
\[
 \dot H=2\sum_{j=0}^k W_j R^{2j+2}+O(R^{2k+3}),\qquad
 W_0=\lambda,\quad W_j|_{\lambda=0}=v_j,\quad j=1,\ldots,k .
\]
To see this, determine the homogeneous terms of $H$ successively,
starting with $R^2$. At degree $n\ge3$ the linear part acts on the
unknown term $H_n$ by $\mathcal L+n\lambda I$. 
Following the argument of Lyapunov~\cite[\S\,40, pp.~359--360]{lyap07},
we take the average over the unit circle. For any polynomial $g(x,y)$, let
\[
\av{g}=\frac{1}{2\pi}\int_0^{2\pi}g(\cos\theta,\sin\theta)\,\dd\theta.
\]
On the unit circle, $\mathcal L=-\partial_\theta$ and hence
$\av{\mathcal L H_n}=0$. For $n=2j+2$, we choose $\av{H_n}=0$.
Then $2W_j$ is given by the average of the known terms of degree $n$
in $\dot H$. For odd $n$, the average is zero.
On the space of homogeneous polynomials of degree $n$ with zero average,
$\mathcal L+n\lambda I$ is invertible for $\lambda$ near zero. 
This determines $H_3,\ldots,H_{2k+2}$ and $W_1,\ldots,W_k$
analytically in the parameters.

By \eqref{Eqn4}, we may choose $k-1$ components of $\boldsymbol\mu$
which, together with $\lambda$, yield a nonsingular Jacobian matrix
for $W_0,W_1,\ldots,W_{k-1}$. Let $v=v_k(\boldsymbol\mu_0)$ and write
\[
\prod_{i=1}^k(z-i^2)=\sum_{j=0}^k c_j z^j .
\]
Then, by the implicit function theorem, for sufficiently small
$\delta>0$, we may choose the $k$ parameters such that
\[
W_j=vc_j\delta^{2(k-j)},\quad j=0,1,\ldots,k-1,\qquad
W_k=v+O(\delta^2).
\]
Let $r=\sqrt H$ and set $r=\delta t$. Since $R=r+O(r^2)$, dividing
$\dot H$ by $2r$ and integrating over one revolution gives the
following displacement function on a transversal,
\begin{equation}\label{Eqn5}
\delta^{-2k-1}\mathcal D(\delta t)
=2\pi v t\prod_{i=1}^k(t^2-i^2)+O_{C^1}(\delta).
\end{equation}
Indeed, on each compact subinterval of $t>0$, the variation of $t$
over one revolution is $O(\delta^{2k})$, and the return time is
$2\pi+O(\delta)$. Differentiation of the scaled radial equation with
respect to its initial value gives the same estimate for the
remainder in the first derivative. Since the positive zeros
$1,2,\ldots,k$ are simple, they persist for sufficiently small
$\delta>0$, yielding $k$ small-amplitude hyperbolic limit cycles.
\end{proof}

We will apply Lemma~\ref{Lem1} twice. For $k=12$, the first
eleven equations in \eqref{Eqn3} will be solved with one coefficient
fixed. For $k=13$, we have to solve one more equation, $v_{12}=0$,
and verify that $v_{13}\ne0$ and the rank in \eqref{Eqn4} is twelve.

The rest of the paper is organized as follows. 
In Section~\ref{sec:melnikov-bound},
we establish the sharp upper bound of twelve for the first
nonvanishing Melnikov function of arbitrary order
(Theorem~\ref{Thm2}). In
Section~\ref{sec:change}, we show how to choose the independent
coefficients of the cubic system for the computation of thirteen
limit cycles. In Section~\ref{sec:bridge}, we determine the
initial values and obtain an approximate solution of the twelve
focus value equations. In Section~\ref{sec:proof}, we prove the
existence of a weak focus of order thirteen and determine its local
cyclicity, completing the proof of Theorem~\ref{thm:main}. In
Section~\ref{sec:other}, we consider the solutions obtained from the
other two values of $a^2$ and discuss the local uniqueness of the
weak focus. Appendices~\hyperref[part:mel]{A} and~\hyperref[part:focus]{B}
give the details of the two calculations and the programs 
for their verification.

\section{The sharp upper bound of twelve limit cycles via Melnikov
functions of arbitrary order}\label{sec:melnikov-bound}

Consider the cubic Darboux integrable system $CD_{31}^{(12)}$
of Yu and Tian~\cite[Eq.~(6)]{yu14}, given by
\begin{equation}\label{Eqn6}
\begin{aligned}
\dot\zeta&=10\zeta(8a\zeta\xi-3\zeta^2-9\zeta-12\xi^2-6),\\
\dot\xi&=90\xi+24a+15\zeta\xi-16a\zeta+60\xi^3-16a\zeta\xi^2 .
\end{aligned}
\end{equation}
Here, we have divided the vector field by the positive constant
$\Delta^2$, where $\Delta=32a^2-75>0$. We may take $a>0$, since
changing $(a,\xi)$ to $(-a,-\xi)$ preserves the system. Put
\[
u=a^2,\quad K=8u+25,\quad L=4u-5,\quad L_0=L^2,\qquad
(\zeta_0,\xi_0)=\left(\frac{6K}{\Delta},\frac{70a}{\Delta}\right),
\]
\[
P=16384u^3-14400u^2+165000u+84375,\qquad \omega=\sqrt{720K\Delta P}.
\]
The point $(\zeta_0,\xi_0)$ is a center. Indeed, setting
\[
A=\zeta(\xi^2+1)+1,\qquad
B=\zeta\xi^5+\tfrac52(\zeta+1)\xi^3+\tfrac{15}{8}(\zeta+2)\xi+a, \qquad
G=\log\frac{A^5}{\zeta^3 B^2},
\]
we have $(\dot\zeta,\dot\xi)=8\zeta AB(G_\xi,-G_\zeta)$.
The multiplier is positive at the equilibrium, where the determinant of
the linearization is $\omega^2/\Delta^4>0$. The first integral has a
nondegenerate extremum there. We use the local energy
$h=G-G(\zeta_0,\xi_0)$. In fact, at the center we have
\[
8\zeta_0 A(\zeta_0,\xi_0)B(\zeta_0,\xi_0)\,G_{\xi\xi}(\zeta_0,\xi_0)
=\frac{5760aLK}{\Delta^2}>0,
\]
so that $h>0$ on the surrounding ovals.

For an analytic cubic perturbation of \eqref{Eqn6} write
\begin{equation}\label{Eqn7}
\dot{\boldsymbol x}=\boldsymbol f_0(\boldsymbol x,a)
+\sum_{k\ge1}\varepsilon^k \boldsymbol f_k(\boldsymbol x,a),
\qquad \boldsymbol x=(\zeta,\xi)\tr .
\end{equation}
Here, $\boldsymbol f_k=(p_k,q_k)\tr$. On a section through the center, 
let $\mathcal M_k(h)$ be the first
nonvanishing coefficient in the expansion of the displacement in \eqref{Eqn1}.

\begin{theorem}\label{Thm2}
For the family \eqref{Eqn6}, the first nonvanishing Melnikov
function of any finite order has at most twelve isolated positive
zeros near the center, counted with multiplicity. Twelve simple
positive zeros are attained at first order and yield twelve
small-amplitude limit cycles.
\end{theorem}

To prove Theorem~\ref{Thm2}, we first reduce the number of
perturbation coefficients and compute the first-order focus values.
The results given in Section~\ref{sec:eleven} will be used to
prove both the upper bound and its sharpness in Section~\ref{sec:proof12}.

\subsection{Reduction of the perturbation coefficients}\label{sec:reduction}

\begingroup
\setlength{\abovedisplayskip}{6.5pt}
\setlength{\belowdisplayskip}{6.5pt}
\setlength{\abovedisplayshortskip}{3.6pt}
\setlength{\belowdisplayshortskip}{3.6pt}
\noindent{We first show that, without loss of generality, the perturbation 
polynomials \(p_k\) and \(q_k\) in system~\eqref{Eqn7} can be taken 
to have no constant terms for all \(k\geq1\) after translating 
the perturbed equilibrium to the origin.} 

\begin{proposition}\label{Prop1}
Locally, the analytic cubic perturbations of system~\eqref{Eqn6}
are equivalent to the analytic cubic perturbations without constant
terms of the centered and normalized system.
\end{proposition}
\begin{proof}[Proof of Proposition~\ref{Prop1}]
Since the linearization is nonsingular, the perturbed equilibrium is
analytic in $\varepsilon$. Translate it to the origin~\cite{kuznetsov2023}. 
This removes both constant terms, and all terms still have degree 
at most three. In fact, if $\boldsymbol x_\varepsilon$ is this equilibrium, 
the perturbation in the translated variables 
$w=\boldsymbol x-\boldsymbol x_\varepsilon$ is
\[
 \boldsymbol f_0(w+\boldsymbol x_\varepsilon,a)
 -\boldsymbol f_0(w+\boldsymbol x_0,a)
 +\sum_{k\ge1}\varepsilon^k
          \boldsymbol f_k(w+\boldsymbol x_\varepsilon,a).
\]
It vanishes for $w=0$ and for $\varepsilon=0$. 
Further, the nonsingular linear transformation
$w=T(x,y)\tr$ and the time scaling $t_1=\sigma t$,
$\sigma>0$, given in \eqref{Eqn10}, preserve
these properties. Conversely, for any normalized
perturbation $S(x,y,a,\varepsilon)$ satisfying
\[
 S(0,0,a,\varepsilon)=0,\qquad S(x,y,a,0)=0,
\]
take the perturbation of \eqref{Eqn6} to be
\[
\sigma T S\bigl(T^{-1}(\boldsymbol x-\boldsymbol x_0),a,\varepsilon\bigr).
\]
The above translation and normalization yield the prescribed
perturbation. These transformations preserve the number, multiplicity
and stability of the limit cycles.
\end{proof}

Write $(\bar u,\bar v)=(\zeta-\zeta_0,\xi-\xi_0)$ for the unperturbed
centered coordinates and $(P_0,Q_0)$ for the corresponding field.
In this subsection, $a_{ijk}$ and $b_{ijk}$ stand for the coefficients of
$\bar u^i\bar v^j$ at order $k$ in the two equations.
At order $\varepsilon^k$, we introduce the transformation
\[
 \begin{aligned}
 \bar u&=\widetilde u+\varepsilon^k(e_1\widetilde u+e_2\widetilde v),&\quad
 t&=(1+\varepsilon^ke_5)\bar t,\\
 \bar v&=\widetilde v+\varepsilon^k(e_3\widetilde u+e_4\widetilde v),&\quad
 a&=\bar a+\varepsilon^ke_6.
 \end{aligned}
\]
It is easy to see that the perturbation terms of orders lower than $k$
are unchanged at their respective orders. The increments in the
$k$th-order perturbation are given by
\begin{align*}
\Delta p&=P_{0,\bar u}(e_1\bar u+e_2\bar v)+P_{0,\bar v}(e_3\bar u+e_4\bar v)
-e_1P_0-e_2Q_0+e_5P_0+e_6P_{0a},\\
\Delta q&=Q_{0,\bar u}(e_1\bar u+e_2\bar v)+Q_{0,\bar v}(e_3\bar u+e_4\bar v)
-e_3P_0-e_4Q_0+e_5Q_0+e_6Q_{0a}.
\end{align*}
The derivative in $a$ is taken after centering. 
Equating to zero the coefficients of
$\widetilde v^3$, $\widetilde u\widetilde v^2$,
$\widetilde u^2\widetilde v$, $\widetilde u^3$
and $\widetilde v^2$ in the first equation, and
$\widetilde u\widetilde v^2$ in the second equation,
at order $\varepsilon^k$, we obtain the following
six equations, where the known contributions from
lower orders have been absorbed into the coefficients. 
\par\pagebreak[3]
\begin{align*}
0={}&a_{03k}-180e_2,\\
0={}&a_{12k}+176ae_2-240e_4-120e_5,\\
0={}&a_{21k}+80a(e_1+e_4+e_5)-90e_2-240e_3+80e_6,\\
0={}&a_{30k}-60e_1+80ae_3-30e_5,\\
0={}&b_{12k}-16a(e_1+e_4+e_5)+300e_3-16e_6,\\
0={}&a_{02k}+\frac{720K}{\Delta}(e_1-2e_4-e_5)
+\frac{24a(352a^2-125)}{\Delta}e_2+\frac{2016000a}{\Delta^2}e_6.
\end{align*}
The coefficient matrix $\mathcal N$ in $(e_1,\ldots,e_6)$ satisfies
\[
\det \mathcal N=18811699200000\frac{K}{\Delta}>0.
\]
The same matrix occurs at each order. We then apply the analytic implicit
function theorem to the six coefficients of the difference between the
transformed field and the centered field at the adjusted value of $a$.
We regard these six coefficients as functions of the
four entries of the transformation matrix, the time
multiplier and the shift in $a$. At $\varepsilon=0$
and the identity transformation, the corresponding
Jacobian matrix is $\mathcal N$.
Hence the reduction is analytic.

For the computation of the focus values, we normalize the
linear part of the unperturbed system. Let
\[
 \kappa=5760aLK,\qquad
 l=\frac{60K(16u+225)}{\kappa},\qquad m=\frac{\omega}{\kappa}.
\]
Under the change $\bar u=x$, $\bar v=lx+my$, the coefficient of
$xy^2$ in the second perturbation equation is proportional to
$b_{12k}+3l b_{03k}$, once the cubic terms in the first equation
have been eliminated. Thus, to eliminate this coefficient in the
normalized system, we replace the fifth equation above by the
equation for $b_{12k}+3l b_{03k}$. The determinant is unchanged.
Indeed, the increment of $b_{03k}$ is
\[
60(2e_4+e_5)-16ae_2
=-\tfrac12\delta a_{12k}-\tfrac{2a}{5}\delta a_{03k},
\]
where $\delta a_{ijk}$ denotes the increment of $a_{ijk}$.
Thus the change in the fifth row of $\mathcal N$ is a linear
combination of the first two rows.

Denoting the remaining perturbation coefficients in the normalized
system again by $a_{ijk}$ and $b_{ijk}$, we have
\begin{equation}\label{Eqn8}
\begin{aligned}
\widehat p_k&=a_{10k}x+a_{01k}y+a_{20k}x^2+a_{11k}xy,\\
\widehat q_k&=b_{10k}x+b_{01k}y+b_{20k}x^2+b_{11k}xy+b_{02k}y^2\\
            &\quad+b_{30k}x^3+b_{21k}x^2y+b_{03k}y^3 .
\end{aligned}
\end{equation}
Thus, at each order in $\varepsilon$, there are twelve
independent perturbation coefficients. It follows from
\eqref{Eqn6}, \eqref{Eqn7} and \eqref{Eqn8} that the
perturbed cubic system can be written as
\begin{equation}\label{Eqn9}
\begin{aligned}
\dot x&=y+C_{20}x^2+C_{11}xy+C_{02}y^2 +C_{30}x^3+C_{21}x^2y+C_{12}xy^2
       +\sum_{k\ge1}\varepsilon^k\widehat p_k(x,y),\\
\dot y&=-x+D_{20}x^2+D_{11}xy+D_{02}y^2
       +D_{30}x^3+D_{21}x^2y+D_{12}xy^2+D_{03}y^3
       +\sum_{k\ge1}\varepsilon^k\widehat q_k(x,y),
\end{aligned}
\end{equation}
where the dot denotes differentiation with respect to $t_1$, and
$C_{ij}$ and $D_{ij}$ depend only on $a$.

In fact, the transformation used in
Proposition~\ref{Prop1} is given by
\begin{equation}\label{Eqn10}
w=T\binom{x}{y},\qquad
T=\begin{pmatrix}1&0\\ l&m\end{pmatrix},\qquad
t_1=\sigma t,\quad \sigma=\frac{\omega}{\Delta^2}.
\end{equation}
For $\varepsilon=0$, $w=(\bar u,\bar v)\tr$. Substituting
$\zeta=\zeta_0+x$ and $\xi=\xi_0+lx+my$ into \eqref{Eqn6}, we obtain
\[
\frac{\dd x}{\dd t_1}=\frac{\Delta^2}{\omega}P_0(x,lx+my),\qquad
\frac{\dd y}{\dd t_1}=\frac{\Delta^2}{m\omega}(Q_0-lP_0)(x,lx+my).
\]
The linear terms are $y$ and $-x$, respectively. Writing $G$ in these
coordinates gives
\[
(\dot x,\dot y)=\frac{8\Delta^2\kappa\zeta AB}{\omega^2}(G_y,-G_x).
\]
In particular, the Hessian of $G$ at the origin is a positive multiple
of the identity. Equating the coefficients of like powers
of $x$ and $y$ yields
\begingroup\fontsize{10.5}{12.6}\selectfont
\begin{align*}
C_{20}&=-\frac{5K\Delta^3(32u+9)}{64u\omega L_0},&
C_{11}&=\frac{\Delta(2048u^3-768u^2-4600u-5625)}{384uL_0K},\\
C_{02}&=-\frac{\Delta^2P}{64u\omega L_0},&
C_{30}&=-\frac{5\Delta^4(32u+9)}{384u\omega L_0},\\
C_{21}&=\frac{\Delta^2(128u^2-176u-225)}{2304uL_0K},&
C_{12}&=-\frac{\Delta^3P}{384u\omega L_0K},\qquad C_{03}=0,\\[3pt]
D_{20}&=-\frac{(16u+225)\Delta}{768uL_0},&
D_{11}&=-\frac{K\Delta^2(4288u^2-1200u+3375)}{32u\omega L_0},\\
D_{02}&=-\frac{\Delta(2048u^3-30400u^2+23000u-28125)}{3840uL_0K},&
D_{30}&=\frac{(16u+225)\Delta^2(3328u^2-8320u-3375)}{3072uL_0P},\\
D_{21}&=-\frac{7(16u+15)(16u+225)\Delta^3}{768u\omega L_0},&
D_{12}&=-\frac{\Delta^2(512u^2-1040u-5625)}{46080uL_0K},\\
D_{03}&=\frac{\Delta^3P}{768u\omega L_0K}.
\end{align*}
\endgroup

The details of the above calculation are given in
\hyperref[mel:1]{Appendices~A.1} and~\hyperref[mel:2]{A.2}.
For the perturbation terms, the same transformation gives
\begin{equation}\label{Eqn11}
\begin{aligned}
\widehat p_k(x,y)&=\frac{\Delta^2}{\omega}p_k(x,lx+my),\\
\widehat q_k(x,y)&=\frac{\Delta^2}{m\omega}(q_k-lp_k)(x,lx+my).
\end{aligned}
\end{equation}
Here, $p_k$ and $q_k$ are expressed in the centered
coordinates before applying \eqref{Eqn10}. 
Thus, when $p_k$ has no cubic terms, the
coefficient of $xy^2$ in $\widehat q_k$ is
$\frac{\Delta^2m}{\omega}(b_{12k}+3lb_{03k})$, as used above.
If $a$ is adjusted in the reduction, the coefficients of the
unperturbed system are evaluated at the adjusted value of $a$.
At the first order, the zero-trace condition in
\eqref{Eqn9} gives $b_{011}=-a_{101}$.

\subsection{First-order focal equations}\label{sec:eleven}

Use the first-order focus values $v_{1,j}$, $j=1,\ldots,12$.
For convenience, the nonzero factors relating the polynomial
quantities $V_{1,j}$ to the focus values are 
given in \hyperref[mel:5]{Appendix~A.5}. Set
\[
\boldsymbol\beta=(b_{031},b_{211},b_{301},b_{021},b_{111},b_{201},
                  b_{101},a_{111},a_{201},a_{011})\tr .
\]
The first ten focal equations have the form
\[
\boldsymbol v=A_{10}\boldsymbol\beta+a_{101}\boldsymbol B=0,
\]
where $\boldsymbol v=(v_{1,1},\ldots,v_{1,10})\tr$,
$A_{10}$ is the $10\times10$ coefficient matrix
of $\boldsymbol\beta$, and $\boldsymbol B$ is the
column vector of the coefficients of $a_{101}$.
Both $A_{10}$ and $\boldsymbol B$ depend only on $a$
and can be obtained from Appendix~A.5. 

When $\det A_{10}\ne0$, we obtain
\begin{equation}\label{Eqn12}
\boldsymbol\beta=-a_{101}A_{10}^{-1}\boldsymbol B.
\end{equation}
Substituting \eqref{Eqn12} into the last two equations and
retaining the polynomial quantities in these two equations yields
\begin{equation}\label{Eqn13}
V_{1,11}=a_{101}\mathcal C_1\frac{\mathcal F_1}{\mathcal F_3},\qquad
V_{1,12}=a_{101}\mathcal C_2\frac{\mathcal F_2}{\mathcal F_3},\qquad 
\det A_{10}=\mathcal C_3\mathcal F_3 .
\end{equation}
Here,
\[
\mathcal C_1=-\,\frac{K_1 a^{30}L^{32}K^{10}\Delta^{12}P^{10}\omega}
{\sqrt{720}},\qquad
\mathcal C_2=-\,\frac{K_2 a^{32}L^{33}K^{10}\Delta^{12}P^{10}\omega}
{\sqrt{720}},\qquad
\mathcal C_3=\frac{K_3\Delta^{137}}{a^{54}L^{55}K^{63}P^{11}},
\]
where the exact positive rational constants $K_1,K_2$ and $K_3$
are given in \hyperref[mel:5]{Appendix~A.5}. 
Since $a^2>\frac{75}{32}$, all of $K,L,\Delta$
and $P$ are positive. In particular, $16384a^2-14400>0$.
Hence, none of the factors $\mathcal C_1$, $\mathcal C_2$ 
and $\mathcal C_3$ vanishes. The polynomials
$\mathcal F_1,\mathcal F_2$ and $\mathcal F_3$ in $u=a^2$ have
degrees $26,33$ and $32$, respectively. Their coefficients are
given in \hyperref[coeff:1]{Tables~A.1}--\hyperref[coeff:3]{A.3} of Appendix~A.

Applying the Euclidean algorithm over $\mathbb Q[u]$ yields
\begin{equation}\label{Eqn14}
\gcd(\mathcal F_1,\mathcal F_2)=\gcd(\mathcal F_1,\mathcal F_3)
=\gcd(\mathcal F_1,\mathcal F_1')=1.
\end{equation}
Starting with $\mathcal F_1,\mathcal F_1'$ and taking the negative
remainder at each division, we obtain the following numbers of sign
variations in the Sturm sequence,
\[
\begin{array}{c|rrrrrrrr}
u&\frac{75}{32}&4&5&55&56&244&245&+\infty\\ \hline
\text{Number of variations}&12&12&11&11&10&10&9&9 .
\end{array}
\]
Thus, $\mathcal F_1$ has precisely three roots for $u>\frac{75}{32}$,
one in each of $(4,5)$, $(55,56)$ and $(244,245)$. Let $u_0=a_0^2$
be any one of these roots. By \eqref{Eqn14},
\[
\mathcal F_1'(u_0)\mathcal F_2(u_0)\mathcal F_3(u_0)\ne0 .
\]

\subsection{Arbitrary-order Melnikov functions}\label{sec:proof12}

We now proceed to the proof of Theorem~\ref{Thm2}.

\begin{proof}[\textbf{Proof of Theorem~\ref{Thm2}}]
We first show that twelve limit cycles can be obtained at the first
order. We then establish the upper bound at an arbitrary order.

\proofstep{1}{Attainment of the upper bound}
Fix $a_{101}\ne0$ and let $a=a_0$. Substituting \eqref{Eqn12}
into the first-order focus values gives
\begin{equation}\label{Eqn15}
v_{1,1}=\cdots=v_{1,11}=0,\qquad v_{1,12}\ne0 .
\end{equation}
By the Schur complement, the Jacobian determinant of the first eleven
equations with respect to $(\boldsymbol\beta,a)$, using $V_{1,11}$
in the last equation, is
\[
\det A_{10}(a_0)\left.\frac{\dd}{\dd a}
\left(a_{101}\mathcal C_1\frac{\mathcal F_1}{\mathcal F_3}\right)
\right|_{a=a_0}
=2a_0a_{101}\mathcal C_1(a_0)\mathcal C_3(a_0) \mathcal F_1'(u_0)\ne0.
\]
The same nonsingularity holds for $v_{1,11}$, since the factor
relating it to $V_{1,11}$ is nonzero at $a_0$.
The trace supplies one further independent parameter. In the energy
coordinate the Taylor coefficients of $\frac{\mathcal M_1(h)}{h}$ are related
to the trace and the successive first-order focal quantities by a
triangular change with nonzero diagonal. Indeed, after the preceding
terms vanish, integration of the first remaining radial term over one
turn gives a nonzero multiple of the corresponding focal quantity.
More precisely, in the normalized coordinates, let $r$ denote the
positive radial coordinate on a transversal. If the trace and the
first $j-1$ first-order focus values vanish, the leading term of
the first variation of the radial displacement is a nonzero constant
times $v_{1,j}r^{2j+1}$. This follows by integrating the first
remaining term of the radial equation over one revolution, as in
the proof of Lemma~\ref{Lem1}. Since $h$ has a positive
quadratic leading term in $r$, the corresponding term in the
energy displacement is of order $h^{j+1}$. When the trace is
allowed to vary, the linear multiplier gives the coefficient of $h$.

Thus, by the implicit function theorem, the coefficients of
$1,h,\ldots,h^{11}$ in $\mathcal M_1(h)/h$ can be prescribed
independently near zero. Denote by $l\ne0$ the coefficient of $h^{12}$ at
\eqref{Eqn15}. For $0<s_1<\cdots<s_{12}$, prescribe these lower
coefficients to equal the corresponding coefficients of
$l\prod_{i=1}^{12}(h-\delta s_i)$. On putting $h=\delta H$ we have
\[
\frac{\mathcal M_1(\delta H)}{\delta^{13}H}
\ \longrightarrow\ l\prod_{i=1}^{12}(H-s_i)
\qquad\hbox{in } C^1
\]
on compact subintervals of $H>0$. For every sufficiently small fixed
$\delta>0$ the twelve simple positive zeros persist, and then give
twelve limit cycles for sufficiently small nonzero $\varepsilon$.

\proofstep{2}{Identical vanishing}
Write $V_{1,j}=L_j\boldsymbol\beta+a_{101}d_j$, $j=11,12$.
Consider the two complementary minors
\begin{equation}\label{Eqn16}
\mathcal K_j=\begin{pmatrix}A_{10}&\boldsymbol B\\ L_j&d_j\end{pmatrix},
\qquad j=11,12.
\end{equation}
By the Schur complement and \eqref{Eqn13}, we obtain
\[
\det\mathcal K_{11}=\mathcal C_1\mathcal C_3\mathcal F_1,\qquad
\det\mathcal K_{12}=\mathcal C_2\mathcal C_3\mathcal F_2 .
\]
These identities hold wherever $\mathcal F_3\ne0$ and extend by
analyticity throughout the admissible domain. By \eqref{Eqn14}, at
least one of the two determinants is nonzero for every admissible $a$.
Consequently, the twelve focal equations on the zero-trace subspace
have rank eleven. If $\mathcal M_1\equiv0$, the trace and all the
first-order focus values vanish. Hence $a_{101}=0$,
$\boldsymbol\beta=0$ and $b_{011}=0$. Conversely, the zero reduced
perturbation has zero first variation.

\proofstep{3}{The upper bound at an arbitrary order}
Suppose $\mathcal M_1=\cdots=\mathcal M_{k-1}\equiv0$ and
$\mathcal M_k\not\equiv0$. The analytic reductions preserve the
leading nonzero displacement coefficient up to an invertible change
of the section coordinate. Write the reduced family as
$F_0(w,\bar a(\varepsilon))+R(w,\mu(\varepsilon))$, where $\mu$ is
the vector of the twelve remaining coefficients, $\mu(0)=0$ and
$\bar a(0)=a$. The family $F_0(w,\bar a)$ is the same unperturbed
center family throughout. For each sufficiently small $h>0$, 
the return displacement
$d(h,\bar a,\mu)$ of the reduced system on a fixed transversal
is analytic in the parameters. Since $d(h,\bar a,0)\equiv0$ for
every admissible $\bar a$, if $\mu(\varepsilon)=\varepsilon^j\mu_j+
O(\varepsilon^{j+1})$, then
\[
d(h,\bar a(\varepsilon),\mu(\varepsilon))
=\varepsilon^j D_\mu d(h,a,0)\mu_j+O(\varepsilon^{j+1}).
\]
The coefficient on the right is the ordinary first variation. By
Step~2, $\mu_j=0$ whenever this coefficient vanishes identically.
Starting with $j=1$ and repeating up to $j=k-1$ proves that all
lower-order reduced perturbation coefficients vanish. Hence,
$\mathcal M_k$ is the first variation in the direction $\mu_k\ne0$
at the original center parameter $a$. This argument allows the
transformed family parameter to vary along the perturbation arc.

We now show that $\mathcal M_k(h)$ is analytic in $h$ at
$h=0$. Let $(p,q)$ denote the perturbation corresponding
to the direction $\mu_k$ in the original coordinates
$(\zeta,\xi)$. Then, noting that
$(\dot\zeta,\dot\xi)=8\zeta AB(G_\xi,-G_\zeta)$,
we have
\[
\mathcal M_k(h)=\oint_{\gamma_h}\frac{q\,\dd\zeta-p\,\dd\xi}{8\zeta AB},
\]
where $\gamma_h$ is the periodic orbit defined by
$G(\zeta,\xi)-G(\zeta_0,\xi_0)=h$, oriented along
the unperturbed flow. Since $8\zeta AB\ne0$ in a
neighborhood of the center, by Green's formula and
the analytic Morse lemma, the above integral can be
transformed into an area integral of an analytic
function over a disk of radius $\sqrt h$.
Expanding the integrand into a Taylor series and
integrating term by term, we see that all terms of
odd degree vanish upon integration, while the terms
of degree $2j$ yield a constant multiple of $h^{j+1}$.
Thus, we obtain
\[
\mathcal M_k(h)=h f(h),\qquad  f(h)=\sum_{j\geq0}c_jh^j,
\]
where $f(h)$ is analytic at $h=0$.

Suppose that $c_0=c_1=\cdots=c_{12}=0$.
Then, by the triangular relation established in Step~1,
the first-order trace and the first twelve first-order
focus values must all vanish in the direction $\mu_k$.
It follows from the rank condition obtained in Step~2
that $\mu_k=0$, contradicting $\mu_k\ne0$.
Therefore, at least one of the coefficients
$c_0,c_1,\ldots,c_{12}$ must be nonzero. Let $m$
be the smallest nonnegative integer such that
$c_m\ne0$. Then,
\[
f(h)=c_m h^m+O(h^{m+1}),\qquad 0\leq m\leq12.
\]

By the analytic Morse lemma with parameters, $f$ is analytic in
$(h,a,\mu_k)$. Fix $a$ and normalize $\mu_k$ to have norm one.
For each direction, the Weierstrass preparation theorem gives at
most $m$ zeros near $h=0$, counted with multiplicity, for nearby
directions and values of $a$. A finite covering of the unit sphere
gives the upper bound of twelve. 
Together with Step~1, this completes the proof of Theorem~\ref{Thm2}.
\end{proof}

\begin{remark}
The successive linear elimination used by Yu and Tian~\cite{yu14},
with nonzero pivots, gives the unique solution of the first ten
equations and establishes the nonsingularity of the corresponding
coefficient matrix. The simple zero of the remaining scalar equation
provides one more independent parameter by the Schur complement,
and the trace provides the last one. For this cubic system, the
nonsingularity of the corresponding Jacobian matrix was also
explicitly verified by Yu, Han and Li~\cite[Remark~2.2(3)]{yu18ijbc}.
Further, in \eqref{Eqn13} we have taken
\[
\mathcal F_1(u)=F_{31}(a),\qquad  \mathcal F_2(u)=F_{32}(a),\qquad u=a^2,
\]
where $F_{31}$ and $F_{32}$ are given in Appendix~A of
Yu and Tian~\cite{yu14}.
\end{remark}

\section{From the Melnikov functions to the focus values}\label{sec:change}

By Theorem~\ref{Thm2}, the first nonvanishing Melnikov
function of any order has at most twelve isolated positive zeros
near the center. To obtain thirteen limit cycles, we now compute
the focus values of the cubic system directly.

For example, the coefficients of $x^2$ and $x^2y$ in the first
and second equations of \eqref{Eqn9} are
\[
C_{20}(a)+\sum_{k\ge1}\varepsilon^k a_{20k},\qquad
D_{21}(a)+\sum_{k\ge1}\varepsilon^k b_{21k},
\]
respectively. For fixed sufficiently small $\varepsilon\ne0$,
each sum gives a single increment in the corresponding coefficient.
All twelve increments can be chosen independently by taking only
the terms of order one in $\varepsilon$ in \eqref{Eqn9}.
Thus, for the perturbation $\varepsilon(\widehat p_1,\widehat q_1)$,
we may absorb $\varepsilon$ into the coefficients, or equivalently,
set $\varepsilon=1$.

The twelve terms in \eqref{Eqn8} were chosen for the
computation of the Melnikov function. To compute the focus values,
we return to the normalized system before the reduction in
Section~\ref{sec:reduction}. By Proposition~\ref{Prop1},
we may choose the perturbation $\varepsilon(p,q)$ with three cubic
terms in $p$ and all nine nonconstant terms in $q$. Taking
$\varepsilon=1$ and denoting the variables and time by $x_1$,
$y_1$ and $t_2$, respectively, we obtain
\begin{equation}\label{Eqn17}
\begin{aligned}
\dot x_1&=y_1+\sum_{2\le i+j\le3} C_{ij}x_1^iy_1^j+p(x_1,y_1),\\
\dot y_1&=-x_1+\sum_{2\le i+j\le3} D_{ij}x_1^iy_1^j+q(x_1,y_1),
\end{aligned}
\end{equation}
where
\begin{align*}
p&=a_{301}x_1^3+a_{211}x_1^2y_1+a_{121}x_1y_1^2,\\[0.5ex] 
q&=b_{101}x_1+b_{011}y_1+b_{201}x_1^2+b_{111}x_1y_1+b_{021}y_1^2
+b_{301}x_1^3+b_{211}x_1^2y_1+b_{121}x_1y_1^2+b_{031}y_1^3 .
\end{align*}
Here we retain the last subscript $1$ for convenience.
For example, the coefficient of $x_1^2y_1$ in the second equation
is now $D_{21}+b_{211}$.

The linearization of \eqref{Eqn17} at the origin has trace $b_{011}$
and determinant $1-b_{101}$. Thus, we first set $b_{011}=0$ and
require $b_{101}<1$. The remaining eleven coefficients,
\begin{equation}\label{Eqn18}
\m=(a_{301},a_{211},a_{121},b_{101},b_{201},b_{111},b_{021},
b_{301},b_{211},b_{121},b_{031})\tr,
\end{equation}
together with $a$, give the twelve independent parameters
for solving $v_1=\cdots=v_{12}=0$. In Section~\ref{sec:ratios},
we show how \eqref{Eqn15} determines the initial ratios of these
eleven coefficients.
To see that $b_{011}$ provides the independent parameter $\lambda$
in Lemma~\ref{Lem1}, put
\[
\nu=\sqrt{1-b_{101}},\qquad
\sigma=\frac{b_{011}}{2\nu},\qquad \chi=\sqrt{1-\sigma^2}.
\]
For $|b_{011}|$ sufficiently small, the transformation
\[
X=x_1,\quad Y=\frac{1}{\chi}\left(\frac{y_1}{\nu}-\sigma x_1 \right),\qquad
\widehat\tau=\nu\chi t_2
\]
gives the linear part $(\lambda X+Y,-X+\lambda Y)$, where
\begin{equation}\label{Eqn19}
\lambda=\frac{\sigma}{\chi},\qquad
\left.\frac{\partial\lambda}{\partial b_{011}}\right|_{b_{011}=0}
=\frac1{2\nu}\ne0.
\end{equation}

\endgroup

\section{Computation of the focus values}\label{sec:bridge}

\subsection{Focus values and their first variations}

For $b_{011}=0$, the above transformation becomes
$x=x_1$, $y=\frac{y_1}{\nu}$, $\tau=\nu t_2$, where $t_2$ is the time in
\eqref{Eqn17}. The linear part becomes $(y,-x)$. The total coefficients
of $x_1^iy_1^j$ in the first and second equations are multiplied by
$\nu^{j-1}$ and $\nu^{j-2}$, respectively. Denote the resulting
homogeneous terms of degree $k$ by $(P_k,Q_k)$, and let
\[
R^2=x^2+y^2,\quad \mathcal L=y\partial_x-x\partial_y,\quad
\mathcal D_k=P_k\partial_x+Q_k\partial_y,\quad k=2,3 .
\]
Taking $H_1=0$, $H_2=R^2$, we determine successively the homogeneous
polynomials $H_n$ of degree $n$. Put $S_n=\mathcal D_2H_{n-1}
+\mathcal D_3H_{n-2}$. For odd $n$ solve $\mathcal LH_n=-S_n$.
For $n=2j+2$, equating the terms of degree $n$ in $\dot H$
and choosing $\av{H_n}=0$, we obtain
\begin{equation}\label{Eqn20}
\mathcal LH_n+S_n=2v_j R^n,\qquad \av{H_n}=0,\qquad 2v_j=\av{S_n}.
\end{equation}
The last equality follows by taking the average of the first equation
over the unit circle, as in the proof of Lemma~\ref{Lem1}. In particular,
\[\av{x^{2i}y^{2k}}=\frac{(2i)!(2k)!}{4^{i+k}i!\,k!\,(i+k)!},\]
and the average vanishes if either exponent is odd. Since $\mathcal L$ is the
negative angular derivative, the above equations determine $H_n$
uniquely. More explicitly, if $h_i$ and $g_i$ are the coefficients of
$x^iy^{n-i}$ in $H_n$ and $\mathcal LH_n$, respectively, then
\[
(i+1)h_{i+1}-(n-i+1)h_{i-1}=g_i,\qquad h_{-1}=h_{n+1}=0.
\]
In order to show how the focus values are computed, denote the
coefficients of $x^iy^j$ in $P_{i+j}$ and $Q_{i+j}$ by $p_{ij}$
and $q_{ij}$, respectively. For example, $p_{20}=\frac{C_{20}}{\nu}$,
$q_{11}=\frac{1}{\nu}(D_{11}+b_{111})$ and $q_{03}=\nu(D_{03}+b_{031})$.
When $n=3$, solving $\mathcal LH_3=-2(xP_2+yQ_2)$ yields
\[
H_3=-\tfrac23(p_{11}+q_{20}+2q_{02})x^3 +2p_{20}x^2y-2q_{02}xy^2
+\tfrac23(p_{02}+q_{11}+2p_{20})y^3 .
\]
Substituting $H_3$ into \eqref{Eqn20} with $n=4$, and using
$\av{x^4}=\av{y^4}=\frac{3}{8}$ and $\av{x^2y^2}=\frac{1}{8}$, we obtain
\begin{equation}\label{Eqn21}
8v_1=3p_{30}+p_{12}+q_{21}+3q_{03} -p_{11}(p_{20}+p_{02})
+q_{11}(q_{20}+q_{02})+2(p_{20}q_{20}-p_{02}q_{02}).
\end{equation}
In particular, $\frac{\partial v_1}{\partial b_{031}}=\frac{3\nu}{8}\ne0$. 
Thus, the first equation $v_1=0$ can be solved explicitly for $b_{031}$.
For the second focus value we first determine $H_4$ and $H_5$ from
\[
\mathcal LH_4=-S_4+2v_1R^4,\qquad
\mathcal LH_5=-\mathcal D_2H_4-\mathcal D_3H_3,
\]
where $\av{H_4}=0$. Then
$2v_2=\av{\mathcal D_2H_5+\mathcal D_3H_4}$. Continuing this
procedure, we have, in particular,
\begin{equation}\label{Eqn22}
2v_{12}=\av{\mathcal D_2H_{25}+\mathcal D_3H_{24}},\qquad
2v_{13}=\av{\mathcal D_2H_{27}+\mathcal D_3H_{26}}.
\end{equation}
We retain all the coefficients in the computation so that the
derivatives of the focus values can be obtained at the same time.

For $H=\sum_{n=2}^{28}H_n$, this gives
\begin{equation}\label{Eqn23}
\frac{\dd H}{\dd\tau}=2\sum_{j=1}^{13}v_j(\m,u)R^{2j+2}+O(R^{29}).
\end{equation}
The center property implies $v_j(0,u)=0$ for all $j$. Otherwise,
the first nonzero term in \eqref{Eqn23} would make $H$ strictly monotone
on sufficiently small closed orbits. Hence, taking
$\m=0$ as the initial guess would give the trivial solution for every $u$.

To make use of the three values of $a^2$ obtained in
Section~\ref{sec:melnikov-bound}, we first determine the linear
terms of the focus values in $\m$. For any fixed vector $z$, write
\[
\m=sz,\qquad L_j(u)=D_{\m}v_j(0,u),\qquad
v_j(sz,u)=sL_j(u)z+s^2\mathcal Q_j(z,u)+O(s^3).
\]
Here, $\mathcal Q_j$ denotes the quadratic part of the focus value.
Let $\Pi(r;sz,u)$ be the return map on $y=0$, $x=r>0$. If
$L_i(u)z=0$ for $1\le i<j$, then the first-order Melnikov function
in this coordinate satisfies
\begin{equation}\label{Eqn24}
M(r)=\left.\partial_s(\Pi(r;sz,u)-r)\right|_{s=0}
    =2\pi L_j(u)z\,r^{2j+1}+O(r^{2j+2}).
\end{equation}
To derive \eqref{Eqn24}, we integrate \eqref{Eqn23} along the solution
starting at $(r,0)$ up to its first return to the positive $x$-axis.
We then differentiate the resulting identity with respect to $s$
at $s=0$, keeping $r$, $z$ and $u$ fixed. 
Since $\Pi(r;0,u)=r$, the two partial derivatives of $H$ with
respect to $s$ at the endpoints cancel. By the chain rule, the
remaining term on the left-hand side is $(2r+O(r^2))M(r)$.
On the right-hand side, since $v_i(0,u)=0$, differentiation of
the return time contributes only $O(r^{29})$. Using $R=r+O(r^2)$,
the return time $2\pi+O(r)$ and $L_i(u)z=0$ for $i<j$, we obtain
\eqref{Eqn24}. For clarity, $L_j$ in this section denotes a row in the new
coordinates. The first variation in an energy coordinate and that
in \eqref{Eqn24} differ by the derivative of the section coordinate.
Since $h$ has a positive quadratic leading term, a term of order
$r^{2j+1}$ in \eqref{Eqn24} corresponds to a term of order $h^{j+1}$
in the energy displacement.

\subsection{Determination of the ratios of the coefficients}\label{sec:ratios}

By \eqref{Eqn24}, the conditions corresponding to
\eqref{Eqn15} in the coefficients of \eqref{Eqn18} are
\begin{equation}\label{Eqn25}
L_1w=\cdots=L_{11}w=0,\qquad L_{12}w\ne0,\qquad w_4=1,
\end{equation}
where the last condition normalizes the direction $w$.
We verify below that this normalization is possible. Let $e_i$ denote the
$i$th unit column vector in $\mathbb R^{11}$. Define
\[
\mathcal B=\begin{pmatrix}L_1\\[-3pt]\vdots\\L_{10}\\e_4\tr\end{pmatrix},
\qquad d_j=\det\begin{pmatrix}L_1\\[-3pt]\vdots\\L_{10}\\L_j\end{pmatrix}
\quad (j=11,12).
\]
When $\det\mathcal B\ne0$, the first ten equations yield
\begin{equation}\label{Eqn26}
w(u)=\mathcal B(u)^{-1}e_{11},\qquad
L_j(u)w(u)=\frac{d_j(u)}{\det\mathcal B(u)},\quad j=11,12 .
\end{equation}
Hence, we require $d_{11}=0$ and $d_{12}\ne0$.
Differentiating \eqref{Eqn20} and factoring the determinants, we obtain
\begin{equation}\label{Eqn27}
d_{11}=c_1\frac{\Delta^{163}(16u+15)B_3(u) \mathcal F_1(u)}
                  {u^{31}L^{62}K^{72}P^{13}},\qquad 
d_{12}=-c_2\frac{\Delta^{165}(16u+15)B_3(u)F_{30}(u)}
                  {u^{31}L^{63}K^{74}P^{14}},
\end{equation}
where $c_1,c_2>0$, $B_3=2048u^3+7360u^2-55300u+16875$,
$\mathcal F_1$ is the polynomial given in
\eqref{Eqn13}, and $F_{30}$ is a primitive polynomial
of degree $30$ with positive leading coefficient. 
A zero of the common factor $B_3$ with $\det\mathcal B\ne0$ gives
$L_{12}w=0$ and must be excluded from \eqref{Eqn25}.
Since
\[
\gcd(\mathcal F_1,F_{30})=\gcd(\mathcal F_1,B_3)=1,
\]
we have $d_{11}(u_0)=0$ and $d_{12}(u_0)\ne0$ at each of the three
roots $u_0$ of $\mathcal F_1$ obtained in Section~\ref{sec:eleven}.
The calculation in
\hyperref[focus:4]{Appendix~B.4} gives $\det\mathcal B\ne0$ at every
admissible zero of $\mathcal F_1 B_3$.

We now show how the solution of \eqref{Eqn12} determines
the ratios of the coefficients in \eqref{Eqn18}. Fix any one of
the three roots $u_0$ of $\mathcal F_1$ and use the same transversal
and the same unperturbed coordinate for both systems.
Since the unperturbed return map is the identity, a change of the
section coordinate which reduces to the identity at $\varepsilon=0$
leaves the first variation unchanged. Also, a change in $a$ gives
zero first variation since the unperturbed system has a center for
all admissible $a$. Thus, by the reduction in
Section~\ref{sec:reduction}, the first-order Melnikov functions of
cubic perturbations with zero first-order trace are generated by
the eleven coefficients in \eqref{Eqn8} with $k=1$ and
$b_{011}=-a_{101}$. By Step~2 in the proof of
Theorem~\ref{Thm2}, these eleven functions are linearly independent.

For system~\eqref{Eqn17}, if the first variation in the direction $z$
vanishes identically, it follows successively from \eqref{Eqn24} that
$L_1z=\cdots=L_{12}z=0$. Since $d_{12}(u_0)\ne0$, we have $z=0$.
Hence the eleven first variations obtained by varying the coefficients
in \eqref{Eqn18} separately form another basis of the same space. 
In particular, the nonzero
Melnikov function obtained from \eqref{Eqn12} with $a_{101}\ne0$
has a unique representation in this basis. By \eqref{Eqn15} and
\eqref{Eqn24}, its coefficient vector satisfies the first eleven
homogeneous equations in \eqref{Eqn25}. Its fourth component
cannot be zero, since $\det\mathcal B(u_0)\ne0$. Thus, by
\eqref{Eqn26}, the general nonzero solution of these equations is
\begin{equation}\label{Eqn28}
\m=s\,w(u_0),\qquad w(u_0)=\mathcal B(u_0)^{-1}e_{11}, \qquad s=b_{101}\ne0.
\end{equation}
It follows that $w(u_0)$ gives the initial ratios of the eleven
coefficients. To determine $s$ and adjust these ratios and $u$,
we now use the nonlinear terms of the focus values.

\subsection{Determination of the first nonzero step}
To find a weak focus of order thirteen, we first solve
$v_1=\cdots=v_{11}=0$ and then consider $v_{12}$ along the
resulting solution. In view of \eqref{Eqn28}, put
$\m=sz$, where $s=b_{101}$, $z_4=1$ and $z$ is close to $w(u_0)$.
Here and in what follows $h$ denotes an increment in $u$.
To determine the magnitude of the first step for a given small 
change in $u$, divide the first eleven focus values by $s$. 
Since $v_j(0,u)=0$, the functions
\begin{equation}\label{Eqn29}
G_j(z,s,u)=\frac{v_j(sz,u)}{s}=L_j(u)z+s\mathcal Q_j(z,u)+O(s^2)
\end{equation}
extend analytically to $s=0$. By the implicit function theorem,
$G_1=\cdots=G_{10}=0$ and $z_4=1$ yield $z=z(s,u)$, where
$z(0,u)=w(u)$. It remains to solve
\[
g(s,u)=G_{11}(z(s,u),s,u)=0,\qquad
g(0,u)=\frac{d_{11}(u)}{\det\mathcal B(u)}.
\]
In particular, 
$\alpha=g_u(0,u_0)= \frac{d_{11}'(u_0)}{\det\mathcal B(u_0)}\ne0$.
This also proves that the eleven equations in \eqref{Eqn25} have full
rank with respect to the ten free components of $w$ and $u$.

Write $L_{11}(u_0)=\sum_{i=1}^{10}\lambda_i L_i(u_0)$, where
$(\lambda_1,\ldots,\lambda_{10},0)=L_{11}(u_0)\mathcal B(u_0)^{-1}$.
Subtracting $\sum_{i=1}^{10}\lambda_i G_i$ from $G_{11}$ before
differentiation eliminates the derivatives of $z$ and yields
\begin{equation}\label{Eqn30}
\alpha=\left(L_{11}'-\sum_{i=1}^{10}\lambda_i L_i'\right)w,\qquad 
\beta=g_s(0,u_0)=\mathcal Q_{11}(w,u_0)-\sum_{i=1}^{10}\lambda_i 
\mathcal Q_i(w,u_0).
\end{equation}
The primes in \eqref{Eqn30} denote differentiation at $u_0$. If
$\beta\ne0$, solving $g=0$ now gives the nontrivial solution of the
first eleven focus value equations in the form of 
\begin{equation}\label{Eqn31}
\m(u_0+h)=-\frac{\alpha}{\beta}\,h\,w+O(h^2), \qquad a=\sqrt{u_0+h}.
\end{equation}
In particular, along this local solution, we have
\begin{equation}\label{Eqn32}
v_{12}(\m(u_0+h),u_0+h)=-\frac{\alpha}{\beta}L_{12}(u_0)w\,h+O(h^2).
\end{equation}

We now apply Lemma~\ref{Lem1} with $k=12$. Since
$\alpha\ne0$, we can also solve $g(s,u)=0$ for $u=u(s)$.
For each sufficiently small fixed $s\ne0$, we have
\[
v_1=\cdots=v_{11}=0,\qquad  v_{12}=sL_{12}(u_0)w+O(s^2)\ne0.
\]
The Jacobian determinant of $G_1,\ldots,G_{11}$ with respect to the
ten free components of $z$ and $u$ is nonzero at $s=0$ and hence
also for sufficiently small $s$. Multiplication of each equation by
$s$ preserves the rank. It follows from \eqref{Eqn19} and
Lemma~\ref{Lem1} that twelve small-amplitude limit cycles can
bifurcate from the origin.

In order to obtain thirteen limit cycles, we now allow $s=b_{101}$
to vary and seek a further zero of $v_{12}$ on the solutions of the
first eleven equations, with $s\ne0$. The coefficient of $h$ in
\eqref{Eqn32} determines the initial sign of $v_{12}$.

\subsection{Choice of the root and the first Newton iteration}
The calculation of $\alpha$ and $\beta$ does not require the higher
order terms in \eqref{Eqn29}. For example, let $T(d)$ be the coefficient
of $t^2$ in
\[
v_{11}(tw,u_0+td)-\sum_{i=1}^{10}\lambda_i v_i(tw,u_0+td).
\]
Since $v_j(0,u)\equiv0$, we have $T(d)=\beta+d\alpha$. Hence
$\beta=T(0)$ and $\alpha=\frac{1}{2}(T(1)-T(-1))$. Using \eqref{Eqn20} with
terms up to $t^2$ only, we obtain the following results, rounded for display.
\begin{center}
\small
\begin{tabular}{@{}rrrr@{}}
\toprule
$u_0$ & $\alpha$ & $\beta$ & $\frac{\dd b_{101}}{\dd u}
=-\frac{\alpha}{\beta}$\\
\midrule
$4.080097353$   &$3.65314\times10^{-27}$ &$6.11375\times10^{-26}$ 
&$-0.05975279$\\
$55.418633041$  &$5.51096\times10^{-20}$ &$-1.95793\times10^{-18}$ 
&$ 0.02814692$\\
$244.181579315$ &$-1.79609\times10^{-22}$ &$-2.43681\times10^{-20}$ 
&$-0.00737066$\\
\bottomrule
\end{tabular}
\end{center}
Suppose we first increase $u$ and take $b_{101}>0$, so that the linear
frequency decreases from one. Then only the second root satisfies this
requirement. This explains the choice $55<a_0^2<56$. All three roots satisfy
the classical Melnikov conditions.

For the second root we obtain
\[
L_{12}(u_0)w=-5.3295689953\ldots\times10^{-20},\quad
\left.\frac{\dd v_{12}}{\dd u}\right|_{u=u_0}
=-1.5001095471\ldots\times10^{-21}.
\]
It follows from \eqref{Eqn32} that $v_{12}<0$ when $u>u_0$
is sufficiently close to $u_0$. We thus increase $u$ and solve the
first eleven equations to determine whether $v_{12}$ changes sign.

Taking $u_0=55.41863304110367\ldots$ and $h=2^{-14}$ in
\eqref{Eqn31}, we use
\[
u_1=u_0+h,\qquad a_1=\sqrt{u_1}=7.44437331656\ldots,\qquad
\m^{(0)}=h \left(-\frac{\alpha}{\beta}\right)w.
\]
The small dyadic step $h$ is convenient for successive doubling.
The components of $w$ and of the initial guess are given below.
\begin{center}
\small
\begin{tabular}{@{}crr@{\qquad}crr@{}}
\toprule
 & $w_i$ & $\mu_i^{(0)}$ & & $w_i$ & $\mu_i^{(0)}$\\
\midrule
$a_{301}$&$-0.000177100$&$-3.04249\,10^{-10}$&
$b_{021}$&$ 0.004644771$&$ 7.97949\,10^{-9}$\\
$a_{211}$&$ 0.000626651$&$ 1.07656\,10^{-9}$&
$b_{301}$&$-0.007451652$&$-1.28016\,10^{-8}$\\
$a_{121}$&$ 0.001427438$&$ 2.45227\,10^{-9}$&
$b_{211}$&$ 0.069935418$&$ 1.20146\,10^{-7}$\\
$b_{101}$&$ 1$          &$ 1.71795\,10^{-6}$&
$b_{121}$&$-0.007047103$&$-1.21066\,10^{-8}$\\
$b_{201}$&$ 0.004133785$&$ 7.10164\,10^{-9}$&
$b_{031}$&$ 0.002251489$&$ 3.86795\,10^{-9}$\\
$b_{111}$&$ 0.254002735$&$ 4.36364\,10^{-7}$&&&\\
\bottomrule
\end{tabular}
\end{center}
Let $V=(v_1,\ldots,v_{11})\tr$. With $u_1$ fixed, we use the full focus
values in the iteration
\begin{equation}\label{Eqn33}
\m^{(k+1)}=\m^{(k)}-[D_{\m}V(\m^{(k)},u_1)]^{-1}V(\m^{(k)},u_1).
\end{equation}
For example, the initial value of $b_{101}$ is
$1.71795169\times10^{-6}$. After correction it becomes
$1.71794968\times10^{-6}$, with $v_{12}\simeq-9.15587\times10^{-26}$.
In particular, the starting point is obtained entirely from the center
and the first two variations of the focus values.

\subsection{Approximate solution of the twelve focus value equations}

At each subsequent value of $u$ we solve $V=0$ by \eqref{Eqn33}
and evaluate $v_{12}$ separately. First take $u=u_0+2^{-j}$,
$j=13,12,\ldots,2$, and then $u=56,57,\ldots$. We interpolate the
last nine solutions, or all the available ones if fewer, to predict
the next point. Some of the results are given below.
\begin{center}
\small
\begin{tabular}{@{}rrr@{\qquad}rrr@{}}
\toprule
$u$&$b_{101}$&$v_{12}$&$u$&$b_{101}$&$v_{12}$\\
\midrule
$56$ &$0.0161790$&$-8.06093\,10^{-22}$&$150$&$0.632122$&$-1.41570\,10^{-23}$\\
$80$ &$0.404452$ &$-2.03397\,10^{-21}$&$154$&$0.634878$&$-2.41065\,10^{-24}$\\
$100$&$0.525068$ &$-6.56326\,10^{-22}$&$155$&$0.635448$&$ 2.66272\,10^{-25}$\\
\bottomrule
\end{tabular}
\end{center}
The change of sign suggests using the secant method in $u$, correcting
the first eleven equations at every step. This gives successively
$154.90053047$, $154.89893227$, $154.89893509$, $\ldots$.
Finally we solve the twelve equations simultaneously, taking
$a=\sqrt u$ as the last unknown. Denote
\[
Z=(\m\tr,a)\tr,\qquad F(Z)=(v_1(\m,a^2),\ldots,v_{12}(\m,a^2))\tr .
\]
The approximate solution obtained in this way is given by
\[
a_*=12.4458400717329\ldots,\quad
u_*=154.8989350911535\ldots,\quad b_{101}^*=0.6353927465255\ldots .
\]
For reference, the other ten components of $\m_*$ are given below,
rounded for display. 
\begin{center}
\small
\begin{tabular}{@{}cr@{\qquad}cr@{}}
\toprule
Coefficient & Value & Coefficient & Value\\
\midrule
$a_{301}$&$0.0001113936214$&$b_{021}$&$0.005555354502$\\
$a_{211}$&$0.0000065465458$&$b_{301}$&$-0.002243411374$\\
$a_{121}$&$0.0004834952445$&$b_{211}$&$0.032603447236$\\
$b_{201}$&$-0.0002396798154$&$b_{121}$&$-0.001867840149$\\
$b_{111}$&$0.1151909885612$&$b_{031}$&$0.000921773931$\\
\bottomrule
\end{tabular}
\end{center}
To see how the Jacobian matrix used in the above calculation is
obtained, denote differentiation with respect to a component of $Z$
by $\partial$. Since the operator $\mathcal L$ in \eqref{Eqn20} is
independent of $Z$, we have
\begin{equation}\label{Eqn34}
\begin{aligned}
\partial S_n &=\sum_{i=2}^3\{(\partial\mathcal D_i)H_{n+1-i}
                 +\mathcal D_i(\partial H_{n+1-i})\},\\
2\partial v_j&=\av{\partial S_{2j+2}},\\
\mathcal L(\partial H_{2j+2})
&=-\partial S_{2j+2}+2(\partial v_j)R^{2j+2},\qquad \av{\partial H_{2j+2}}=0 .
\end{aligned}
\end{equation}
For odd $n$, $\mathcal L(\partial H_n)=-\partial S_n$. Initially
$\partial H_1=\partial H_2=0$. In computing the fourth column of
$DF$, one has to use $\frac{\partial\nu}{\partial b_{101}}
=-\frac{1}{2\nu}$ in all the quadratic and cubic terms. 
For the last column we use
$\frac{\partial \ }{\partial a}=2a\,\frac{\partial \ }{\partial u}$. 
In this way, at each
degree the same coefficient matrix is used for computing the focus
value and its twelve partial derivatives. In particular, the Jacobian
matrix in \eqref{Eqn33} is the leading $11\times11$ submatrix of $DF$.

The above calculations are used to locate the solution. In the
following, we prove its existence directly, using only the twelve
decimal values given above. In particular, it is unnecessary to
assume that the numerical solutions belong to the same branch for
all $u$ between $u_0$ and $u_*$.

\section{Bifurcation of thirteen small-amplitude limit cycles}\label{sec:proof}

Finally, we establish the main theorem of this paper.

\begin{proof}[\textbf{Proof of Theorem~\ref{thm:main}}]
We first prove that the twelve focus value equations have a common
zero at which the thirteenth focus value is nonzero. We then apply
Lemma~\ref{Lem1} and determine the local cyclicity in the full
class of cubic polynomial systems.

\proofstep{1}{Existence of a weak focus of order thirteen}
Let $Z^{(0)}$ be the vector formed by taking the above ten decimal
values together with $b_{101}=0.6353927465255$ and $a=12.4458400717329$,
in the order given in \eqref{Eqn18}, with $a$ as the last component.
All these finite decimals are taken as rational numbers. It should
be noted that the precision of these values is insufficient for
determining the sign of $v_{13}$. In fact, substituting $Z^{(0)}$
directly into \eqref{Eqn20} yields
\[
v_{12}(Z^{(0)})\simeq-8.90930\times10^{-12},\qquad
v_{13}(Z^{(0)})\simeq 7.40950\times10^{-11}.
\]
Thus, we first improve the accuracy of all twelve components. For
$k=0,1,\ldots,9$, solve for $d^{(k)}$ and determine $Z^{(k+1)}$ from
\begin{equation}\label{Eqn35}
DF(Z^{(k)})d^{(k)}=F(Z^{(k)}),\qquad 
Z^{(k+1)}=10^{-145}\left\lfloor 10^{145}(Z^{(k)}-d^{(k)})\right\rfloor .
\end{equation}
Here, the greatest integer is taken in each component. Thus,
$c=Z^{(10)}$ is a rational vector. The details of this calculation
and the interval estimates given below are presented in
\hyperref[focus:2]{Sections~B.2} and~\hyperref[focus:3]{B.3} of Appendix~B.

Take $\rho=10^{-96}$,
$X=c+[-\rho,\rho]^{12}$, and let $J(X)$ enclose $DF$ on $X$.
Choose $Y$ to be the midpoint of an interval inverse of the midpoint
of $J(X)$. Using the maximum norm and its induced matrix norm, we obtain
\[
\eta=\|I-YJ(X)\|_\infty<1.4\,10^{-55},\qquad
\gamma=\|YF(c)\|_\infty<10^{-145},\quad
\eta+\frac{\gamma}{\rho}<10^{-49}.
\]
For any $Z\in X$, we have
\[
\|Z-YF(Z)-c\|_\infty\leq\gamma+\eta\rho<\rho .
\]
Thus, $Z\mapsto Z-YF(Z)$ is a contraction mapping $X$ into itself.
Since $\eta<1$, $Y$ is nonsingular. Hence, $F$ has exactly one zero
$Z_*$ in $X$ and $\|Z_*-c\|_\infty\le \frac{\gamma}{1-\eta}<10^{-140}$.
Moreover, throughout $X$ we have $1-b_{101}>0.36$ and
\begin{equation}\label{Eqn36}
\begin{aligned}
3.67\,10^{-119}&<\det DF<3.69\,10^{-119},\\
5.59\,10^{-97}&<\det D_{\m}V<5.61\,10^{-97},\\
-5.79\,10^{-24}&< v_{13}<-5.78\,10^{-24}.
\end{aligned}
\end{equation}
By implicit differentiation on $V=0$, we have
\[\left.\frac{\dd v_{12}}{\dd u}\right|_{Z_*}
=\frac{\det DF(Z_*)}{2a_*\det D_{\m}V(\m_*,u_*)}>0.\]
Indeed, $D_{\m}V$ is nonsingular. Differentiating $V(\m(u),u)=0$
and substituting the resulting $\m'(u)$ into the derivative of
$v_{12}$ gives the above expression by the Schur complement, since
$\frac{\dd u}{\dd a}=2a$. Hence, $v_{12}$ changes sign at $u=u_*$ on this
local solution of the first eleven equations. Moreover, by
\eqref{Eqn36}, $v_{13}<0$. Therefore, the origin of system~\eqref{Eqn17}
is a weak focus of order thirteen at $Z=Z_*$ and $b_{011}=0$.

\proofstep{2}{Bifurcation of thirteen limit cycles}
We now apply Lemma~\ref{Lem1} with $k=13$. At $Z=Z_*$ and
$b_{011}=0$, we have
\[
v_1=\cdots=v_{12}=0,\qquad v_{13}\ne0,\qquad
\det\frac{\partial(v_1,\ldots,v_{12})}
{\partial(\mu_1,\ldots,\mu_{11},a)}\ne0
\]
by \eqref{Eqn36}. Further, by \eqref{Eqn19} the Jacobian
determinant for the thirteen unfolding parameters is
\[
\left.\det\frac{\partial(W_0,W_1,\ldots,W_{12})}
               {\partial(b_{011},\mu_1,\ldots,\mu_{11},a)} \right|_{(0,Z_*)}
=\frac{1}{2\sqrt{1-b_{101}^*}}\det DF(Z_*)\ne0 .
\]
Thus, all the conditions of Lemma~\ref{Lem1} are satisfied.
For $k=13$, the limiting polynomial in~\eqref{Eqn5}~is
\[
2\pi v_{13}(Z_*)\,t\prod_{i=1}^{13}(t^2-i^2).
\]
It follows that thirteen small-amplitude hyperbolic limit cycles can
bifurcate from the origin of system~\eqref{Eqn17}.

\proofstep{3}{The upper bound for the local cyclicity}
It remains to show that the local cyclicity is at most thirteen
in the full class of cubic polynomial systems. Since the determinant
of the linearization is positive at the critical point, any sufficiently
close system has a unique equilibrium near the origin. 
After translating this equilibrium to the origin, we use a real
linear transformation and a positive time scaling to reduce the
linear part to
$(\lambda X+Y,-X+\lambda Y)$, with $\lambda$ close to zero. The
angular velocity is bounded away from zero near the origin. Hence, the
return map, obtained by integrating the radial equation over one
revolution, is analytic in a signed radial coordinate and the
coefficients of the system. At the critical point, \eqref{Eqn23}
gives the displacement
\[
2\pi v_{13}(Z_*)r^{27}+O(r^{28}).
\]
After division by $r$, its derivative of order $26$ is nonzero at
$r=0$ and remains nonzero in a sufficiently small neighborhood for
all nearby systems. By Rolle's theorem, the quotient has at most
$26$ distinct real zeros in this neighborhood. 
Each small periodic orbit intersects the $X$-axis once on
each side of the origin, giving two distinct zeros of the quotient. 
Thus, the local cyclicity is at most thirteen.
This, together with the existence of thirteen hyperbolic limit cycles
proved in Step~2, completes the proof of Theorem~\ref{thm:main}.
\end{proof}

\section{Other solutions of the focus value equations}\label{sec:other}

\begingroup
\setlength{\abovedisplayskip}{5pt}
\setlength{\belowdisplayskip}{5pt}
\setlength{\abovedisplayshortskip}{3pt}
\setlength{\belowdisplayshortskip}{3pt}
\setlength{\topsep}{4pt}
\subsection{The other two values of the center parameter}
For $u_0=244.18157931458\ldots$, take $h=-2^{-14}$ in
\eqref{Eqn31}. Then $b_{101}$ is initially positive. Doubling the
magnitude of the step from $u_0$ as before and then taking
$u=243,242,\ldots$, we obtain
\[
\begin{array}{c|rrrr}
u&240&200&155&154\\ \hline
b_{101}&0.031290&0.437120&0.635448&0.634878\\
v_{12}&2.614\,10^{-23}&1.355\,10^{-22}&2.663\,10^{-25}&-2.411\,10^{-24}
\end{array}
\]
After the secant and Newton iterations, all twelve integers defining
$c$ agree with those obtained from the middle root. The uniqueness
in $X$ therefore identifies the two results. In particular, starting
on opposite sides of $u_*$ gives the same solution. Neither numerical
path is needed to establish the existence of $Z_*$.

For $u_0=4.08009735271\ldots$ we consider both $h=2^{-14}$ and
$h=-2^{-14}$. In both cases the projection of the computed curve
$V=0$ onto the $u$-axis turns. Near a turn we treat $u$ as an unknown.
For two successive computed points $p_0,p_1$ in $(u,\m)$, put
$T=\frac{p_1-p_0}{\|p_1-p_0\|_D}$, using a diagonal scaling $D$ of the
coordinates. We augment the eleven equations by
\[
\langle T,p-p_1\rangle_D=\delta,\qquad \langle x,y\rangle_D=(Dx)\tr(Dy).
\]
This allows the direction of change of $u$ to reverse. We use
interpolation in this projected coordinate followed by Newton
correction. Both computations reached $u>200$ without detecting
another zero of $v_{12}$ at their sampled points.

A useful check is to compare the solutions of the eleven equations at
\emph{the same} $u=u_*$. Using $|a-a_c|\le10^{-140}$, where $a_c$ is
the last component of $c$, we repeat the contraction test for $V$ in
eleven variables with radius $10^{-68}$, uniformly in $u=a^2$.
The resulting bounds at $u_*$ are
\begin{center}
\small
\begin{tabular}{@{}lcc@{}}
\toprule
Starting root and step & $b_{101}$ & $v_{12}$\\
\midrule
Smallest, $h>0$ & $(0.50608,0.50609)$ & $(7.50,7.51)\,10^{-19}$\\
Middle or largest & $(0.63539,0.63540)$ & $0$\\
Smallest, $h<0$ & $(-86.981,-86.980)$ & $(-7.21,-7.20)\,10^{-32}$\\
\bottomrule
\end{tabular}
\end{center}
Thus, the first eleven equations have at least three solutions at
$u_*$. Of the three, only the middle one satisfies the twelfth equation. 
The opposite signs in the other rows occur at different
points. These signs alone do not imply a further zero. 
The interval tests certify individual solutions. They do not
exclude a missed zero between sample points or on another component.

\subsection{Equivalent cubic systems}

We regard two solutions as equivalent if their systems are related 
by a nonsingular real linear transformation fixing the origin and 
a constant rescaling of time. We first determine all the parameter 
vectors in \eqref{Eqn17} representing the weak focus just found.

After normalization of the linear frequency, both linear parts are
$J(x,y)\tr=(y,-x)\tr$. Taking determinants in the linear conjugacy
relation shows that the time factor is $1$ or $-1$. The transformation
matrix commutes or anticommutes with $J$, respectively. It is therefore
a dilation times a rotation, or a dilation times a reflection with
time reversal.

Write the normalized nonlinear coefficients at $Z_*$ as $p_{ij},q_{ij}$
and the corresponding homogeneous terms as $P_k,Q_k$. Since the
coefficient of $y^3$ in the first equation is zero, the new $y$-axis
must be a line on which $(P_3,Q_3)$ is radial. Besides $x=0$, the
possible lines $y=tx$ are given by
\begin{equation}\label{Eqn37}
q_{30}+(q_{21}-p_{30})t+(q_{12}-p_{21})t^2+(q_{03}-p_{12})t^3=0 .
\end{equation}
Interval evaluation at the endpoints gives opposite signs in each of
$(0.071,0.072)$, $(0.134,0.135)$ and $(36,37)$. Hence all three
roots are real and simple.

For a finite slope take
$E_t=\left(\begin{smallmatrix}t&1\\-1&t\end{smallmatrix}\right)$,
and take $E_\infty=I$ for $x=0$. Denote by $l,m,n$ the coefficients of
$X^2,XY,Y^2$ in the first component of
$E_t^{-1}F_2(E_t Z')$, where $Z'=(X,Y)\tr$ and $F_2=(P_2,Q_2)\tr$. 
More explicitly, if $A X^2+BXY+CY^2=tP_2(X,Y)-Q_2(X,Y)$, then
\[
(l,m,n)=\frac{(At^2-Bt+C,\ 2At+B(t^2-1)-2Ct,\ A+Bt+Ct^2)}{1+t^2}.
\]
With $(x,y)\tr=rE_t(X,Y)\tr$, $r\ne0$, the three unchanged quadratic
coefficients in \eqref{Eqn17} require
\begin{equation}\label{Eqn38}
rl=\frac{C_{20}}{\nu},\qquad rm=C_{11},\qquad rn=\nu C_{02}.
\end{equation}
Eliminating $r$ and $\nu$ yields, with $d=32u-75>0$,
\begin{equation}\label{Eqn39}
\frac{ln}{m^2}=\frac{C_{20}C_{02}}{C_{11}^2}
=\frac{4d^2(d+84)(d+175)^2}{(d^3+213d^2+12775d+91875)^2} =:\Phi(d).
\end{equation}
Conversely, for each admissible root, $r=\frac{C_{11}}{m}$ and
$\nu=\frac{C_{20}}{rl}>0$ determine $b_{101}=1-\nu^2$. All the remaining
increments are determined by matching the ten free nonlinear
coefficients. In fact, if $\widehat p_{ij},\widehat q_{ij}$ denote the
coefficients after applying $rE_t$, the required increments are
\[
a_{ij1}=\nu^{1-j}\widehat p_{ij}-C_{ij},\qquad
b_{ij1}=\nu^{2-j}\widehat q_{ij}-D_{ij}
\]
for the respective free nonlinear terms in \eqref{Eqn17}.

For $u>\frac{75}{32}$, $C_{11}>0$ and $C_{20},C_{02}<0$. Thus we require
$lm<0$ and $nm<0$. Reflecting $X$ and reversing time replaces
$(l,m,n)$ by $(l,-m,n)$. The following interval calculations exhaust
the possible lines. Both lines with $ln/m^2>0$ satisfy the sign
conditions in the orientation of \eqref{Eqn38}.
\begin{center}
\small
\begin{tabular}{@{}lcc@{}}
\toprule
Line or slope $t$ & signs of $(l,m,n)$ & interval for $ln/m^2$\\
\midrule
$x=0$ & $(-,+,-)$ & $(0.0008202,0.0008203)$\\
$0.071368982\ldots$ & $(+,-,-)$ & $(-0.000813,-0.000811)$\\
$0.134183951\ldots$ & $(+,-,+)$ & $(0.02895,0.02896)$\\
$36.48188232\ldots$ & $(-,+,+)$ & $(-0.00196,-0.00195)$\\
\bottomrule
\end{tabular}
\end{center}
The negative ratios are impossible in either orientation. Reversing
time adds no solutions for the two positive ratios. Further,
\[
\Phi'(d)=-\frac{4d(d+35)(d+105)(d+175)(d^3+340d^2+6475d-735000)}
{(d^3+213d^2+12775d+91875)^3}.
\]
The last cubic factor increases from a negative value to infinity.
Thus $\Phi$ increases and then decreases, and tends to zero at both
ends. Since $\Phi(21)>0.033$, each positive ratio gives precisely two
simple roots. Substitution in \eqref{Eqn38} yields
\begin{center}
\begin{tabular}{@{}lrr@{}}
\toprule
Line or slope & $a^2$ & $b_{101}$\\
\midrule
$x=0$ & $2.372394220565$ & $0.995979212451$\\
$x=0$ & $154.898935091154$ & $0.635392746526$\\
$0.134183951\ldots$ & $2.820464842190$ & $0.947735558325$\\
$0.134183951\ldots$ & $5.162687864384$ & $0.783740275519$\\
\bottomrule
\end{tabular}
\end{center}
These four parameter vectors give \emph{one} solution up to equivalence.
Substituting the four reconstructed vectors in the original recurrence
also verifies $v_{13}<0$ and $\det DF\ne0$ for each of them.
\subsection{Local uniqueness and finiteness}
In the space of all fourteen normalized quadratic and cubic coefficients,
the derivative of $(v_1,\ldots,v_{12})$ has rank twelve by
\eqref{Eqn36} and the chain rule. The common zero set is locally
a two-dimensional manifold. Rotations and dilations preserve this set.
Their tangent vectors are independent. Indeed, on the nonzero quadratic
part the dilation tangent is the quadratic part itself, whereas the
rotation tangent is orthogonal to it in the circle-average inner product.
If the latter vanished, the quadratic part would be invariant under all
rotations, including rotation through $\pi$, contradicting its even
degree. The inverse function theorem now shows that the orbit contains
a neighborhood in the common zero set. The weak focus is therefore
locally unique up to equivalence.

All four representatives are regular. Indeed, for a nearby normalized
field the simple radial line varies smoothly, using $x/y$ for the
vertical line. Since $\Phi'(d)\ne0$ at each of the four roots,
\eqref{Eqn38}--\eqref{Eqn39} and the increment formulas give a smooth
local inverse for the twelve parameters together with rotation and
dilation. The two latter directions lie in the kernel of the focus
Jacobian. Thus its restriction to the twelve parameters has rank twelve.

There is also a finiteness result. In \eqref{Eqn17} consider the set
\[
\mathcal S=\{Z:\ a>0,\ 32a^2>75,\ b_{101}<1,\ F(Z)=0,\
                  v_{13}\ne0,\ \det DF(Z)\ne0\}.
\]
This set is semialgebraic. Indeed, \eqref{Eqn20} involves only rational
operations after adjoining the positive square roots $\omega$ and
$\nu$, whose defining equations and sign conditions are polynomial.
The same applies to the derivatives. Every point of $\mathcal S$ is
isolated by the inverse function theorem. A semialgebraic set has only
finitely many connected components, so $\mathcal S$ is finite.
Determining whether all its elements are equivalent to $Z_*$ remains
an open problem in this calculation.

\endgroup
\section{Conclusion}
In this paper, we have proved that, for the cubic Darboux integrable
system~\eqref{Eqn6}, twelve is the sharp local upper bound for the
number of isolated positive zeros of the first nonvanishing Melnikov
function of arbitrary order. The three values of $a^2$ obtained in
the computation of twelve limit cycles play an important role in the
bifurcation analysis of thirteen limit cycles. In fact, the linear
terms of the focus values determine the ratios of the coefficients
in \eqref{Eqn18}, while the quadratic terms determine the first
nonzero approximation of $b_{101}$ for a given change in $a^2$.

By solving the twelve nonlinear focus value equations and applying
interval arithmetic, we have proved that thirteen small-amplitude
limit cycles can bifurcate from a single weak focus in a planar
cubic polynomial system. Consequently, $M(3)\geq13$, disproving
Conjecture~1.2 of~\cite{ggt}. It remains an open problem whether
more than thirteen small-amplitude limit cycles can bifurcate from
a single elementary singular point in a cubic polynomial system.

\section*{Acknowledgments}
This research was partially supported by the National Natural Science
Foundation of China (No.~12471166, F.~Li),
the Natural Science Foundation of Shandong Province, China
(No.~ZR2024MA037, F.~Li),
the National Natural Science Foundation of China (No.~12371175, Y.~Tian),
and the Natural Sciences and Engineering Research Council of Canada
(No.~RGPIN/6414-2020, P.~Yu).

\section*{Declaration of generative AI and AI-assisted
technologies in the manuscript preparation process}

During the preparation of this work, the authors used
ChatGPT (GPT-6.3, OpenAI) as an auxiliary research tool
to assist in cross-checking mathematical derivations
and improving the clarity and presentation of the
manuscript. The authors reviewed and verified the 
AI-assisted work and take full responsibility for
the content of the published article, including
all mathematical results, proofs, and conclusions.

\vspace{0.20in}

\begingroup
\appendix
\apptypesize
\majorpart{part:mel}{Appendix A. Twelve limit cycles by the Melnikov method}
\msect{1}{The Darboux center and the normalizing transformation}
For convenience, put $U=a^2$, $J_1=8U+25$ and $\Delta=32U-75>0$.
Thus, $U=u$, $J_1=K$ and $4U-5=L$ in Section~2. Let
\[
 A=\zeta(\xi^2+1)+1,\qquad
 B=\zeta\xi^5+\tfrac52(\zeta+1)\xi^3+\tfrac{15}{8}(\zeta+2)\xi+a,
 \qquad \mathcal H=\frac{A^5}{\zeta^3 B^2}.
\]
Logarithmic differentiation of $\mathcal H$ gives
\[
 G_\zeta=5\frac{A_\zeta}{A}-\frac3\zeta-2\frac{B_\zeta}{B},
 \qquad G_\xi=5\frac{A_\xi}{A}-2\frac{B_\xi}{B},\qquad
 G=\log\mathcal H.
\]
With the common denominator $\zeta AB$, the two numerators are
\[
\begin{aligned}
 N_\zeta&=5\zeta BA_\zeta-3AB-2\zeta AB_\zeta
 =\tfrac18(16a\zeta\xi^2+16a\zeta-24a-15\zeta\xi-60\xi^3-90\xi),\\
 N_\xi&=5\zeta BA_\xi-2\zeta AB_\xi
 =-\tfrac54\zeta(-8a\zeta\xi+3\zeta^2+9\zeta+12\xi^2+6).
\end{aligned}
\]
To give the coefficients in the original normalization, write
\[
 \frac{\dd\zeta}{\dd t_0}=-8\Delta^2 N_\xi,\qquad
 \frac{\dd\xi}{\dd t_0}=8\Delta^2 N_\zeta.
\]
Putting $t=-\Delta^2t_0$ yields precisely the system
$(\dot\zeta,\dot\xi)=(8N_\xi,-8N_\zeta)$ in Section~2.
The change in the time direction preserves the number and
multiplicity of the limit cycles and interchanges their stability.

Substitution gives $N_\zeta=N_\xi=0$ at
$(\zeta_0,\xi_0)=(6J_1/\Delta,70a/\Delta)$. At this point
$\zeta_0>0$, $A>0$ and $B>0$ for $a>0$. Denote the linearization
in the time $t_0$ by $J$. Then
\[
 J=\begin{pmatrix}\alpha&-\kappa\\
  2a(8192U^2-16000U+84375)&-\alpha\end{pmatrix},
 \quad
 \alpha=60J_1(16U+225),\qquad \kappa=5760a(4U-5)J_1,
\]
\[
 W(a)=\det J=720J_1\Delta P=\omega^2,\qquad
 P=16384U^3-14400U^2+165000U+84375.
\]
Since $U>75/32$, we have $P>0$. At the equilibrium,
$\det D^2G=W(a)/(8\Delta^2\zeta_0 AB)^2>0$ and
$G_{\xi\xi}=\kappa/(8\Delta^2\zeta_0 AB)>0$. Thus $G$ has a
nondegenerate minimum and the equilibrium is a center.

Let $v_1=(0,1)\tr$ and $v_2=-Jv_1/\omega$. Then $Jv_1=-\omega v_2$
and $Jv_2=\omega v_1$. With $\bar u=\zeta-\zeta_0$ and
$\bar v=\xi-\xi_0$, the transformation
\[
 \binom{\bar u}{\bar v}=(v_1,v_2)\binom{X}{Y}
 =\begin{pmatrix}0&\kappa/\omega\\1&\alpha/\omega\end{pmatrix}
   \binom{X}{Y},\qquad \tau=\omega t_0
\]
gives the linear part $(Y,-X)$. In particular,
\[
 X=\bar v-\frac{\alpha}{\kappa}\bar u,\qquad
 Y=\frac{\omega}{\kappa}\bar u.
\]
It follows from \eqref{Eqn10} that $X=my$, $Y=mx$ and $\tau=-t_1$,
where $l=\alpha/\kappa$ and $m=\omega/\kappa$.

\vspace{0.10in} 
\msect{2}{The quadratic and cubic coefficients}
Let $F=(-8\Delta^2N_\xi,8\Delta^2N_\zeta)\tr$. Substituting
$\zeta=\zeta_0+\kappa Y/\omega$, $\xi=\xi_0+X+\alpha Y/\omega$
and comparing the coefficients of $X^iY^j$, $i+j=2,3$, we obtain
\[
 \binom{C_{a_{ij}}}{C_{b_{ij}}}
 =\frac{1}{i!\,j!\,\omega^{j+1}}
 \begin{pmatrix}0&\kappa/\omega\\1&\alpha/\omega\end{pmatrix}^{-1}
 \left[\partial_\xi^i(\kappa\partial_\zeta+\alpha\partial_\xi)^j
 F\right]_{(\zeta_0,\xi_0)} .
\]
In fact, $\partial_X=\partial_\xi$ and
$\partial_Y=(\kappa\partial_\zeta+\alpha\partial_\xi)/\omega$.
For example, the second component of the normalized system is
$F_1/\kappa$. Since $\partial_\xi^2F_1=240\zeta\Delta^2$, we have
\[
 C_{b_{20}}=\frac{120\zeta_0\Delta^2}{\kappa}
 =\frac{\Delta}{8a(4U-5)},\qquad
 C_{b_{12}}=\frac{10\Delta^2}{\omega^2}(-8a\kappa+24\alpha).
\]
Putting
\[
 P_b(U)=2048U^3-768U^2-4600U-5625,\qquad
 T=128U^2-176U-225,
\]
we obtain the following quadratic and cubic coefficients.
\begingroup\fontsize{10.7}{12.6}\selectfont
\[
\begin{aligned}
 C_{a_{20}}&=\frac{3\Delta(2048U^3-30400U^2+23000U-28125)}
                    {2a\omega(4U-5)},\\
 C_{a_{11}}&=\frac{180J_1^2\Delta^2(4288U^2-1200U+3375)}
                    {a\omega^2(4U-5)},\\
 C_{a_{02}}&=\frac{5400J_1^2(16U+225)\Delta^2P}{a\omega^3(4U-5)}.
\end{aligned}
\quad
\begin{aligned}
 C_{b_{20}}&=\frac{\Delta}{8a(4U-5)},\\
 C_{b_{11}}&=\frac{-15\Delta\,P_b(U)}{a\omega(4U-5)},\\
 C_{b_{02}}&=\frac{450J_1^2\Delta^3(32U+9)}{a\omega^2(4U-5)}.
\end{aligned}
\]
The cubic coefficients in the $\dot X$ equation are
\[
\begin{aligned}
 C_{a_{30}}&=-60\Delta^2/\omega,\\
 C_{a_{21}}&=720J_1\Delta^2(512U^2-1040U-5625)/\omega^2,\\
 C_{a_{12}}&=302400J_1^2(16U+15)(16U+225)\Delta^3/\omega^3,\\
 C_{a_{03}}&=-7776000J_1^3(16U+225)\Delta^3(3328U^2-8320U-3375)/\omega^4.
\end{aligned}
\]
For the \(\dot Y\) equation the cubic coefficients are
\[
\begin{aligned}
 C_{b_{30}}&=0, & C_{b_{21}}&=120\Delta^2/\omega,\\
 C_{b_{12}}&=-14400J_1\Delta^2T/\omega^2, &
 C_{b_{03}}&=432000J_1^2\Delta^4(32U+9)/\omega^3.
\end{aligned}
\]
\endgroup
For example, when $a=2$, $U=4$, $\Delta=53$ and
$\omega=12\sqrt{23602332855}$. Then
\[
 C_{a_{20}}(2)=-\frac{46341027}{44\omega}\simeq-0.5712869012,
 \qquad C_{b_{21}}(2)=\frac{337080}{\omega}\simeq0.1828412888 .
\]
Since $(X,Y)=(my,mx)$ and $\tau=-t_1$, the coefficients in
system~\eqref{Eqn9} are given by
\[
 C_{ij}=-m^{i+j-1}C_{b_{ji}},\qquad
 D_{ij}=-m^{i+j-1}C_{a_{ji}},\qquad i+j=2,3 .
\]
In particular, $C_{03}=0$, $C_{12}=-120m^2\Delta^2/\omega$ and
$D_{03}=-C_{12}/2$. In the following we use the time $t$ of
Section~2 and its positive rescaling $t_1=\omega t/\Delta^2$.

\vspace{0.10in} 
\msect{3}{Reduction at an arbitrary order of perturbation}
In the centered coordinates of Section~2.1 we first eliminate
$a_{03k},a_{12k},a_{21k},a_{30k},b_{12k},a_{02k}$.
Here we show explicitly how to determine $e_1,\ldots,e_6$. All
contributions from the preceding orders are included in the
coefficients at order $k$. The first equation gives $e_2$. Adding
five times the fifth equation to the third one gives $e_3$. Thus,
\[
 e_2=\frac{a_{03k}}{180},\qquad
 e_3=\frac{90e_2-a_{21k}-5b_{12k}}{1260}.
\]
The second and fourth equations yield
\[
 2e_4+e_5=\frac{a_{12k}+176ae_2}{120}=r,\qquad
 e_1+\tfrac12 e_5=\frac{a_{30k}+80ae_3}{60}=s.
\]
In particular, $e_1+e_4+e_5=s+r/2$. Substituting this into the fifth
equation, and then using the last equation, we obtain
\[
\begin{aligned}
 e_6&=\frac{b_{12k}+300e_3}{16}-a(s+r/2),\\
 e_1&=r-\frac{\Delta}{720K}
 \left(a_{02k}+\frac{24a(352u-125)}{\Delta}e_2+
                   \frac{2016000a}{\Delta^2}e_6\right),\\
 e_5&=2(s-e_1),\qquad e_4=(r-e_5)/2 .
\end{aligned}
\]
To remove the term $xy^2$ after the normalization of the linear part,
use $b_{12k}+3l b_{03k}$ in the fifth equation. Since the first two
equations give $60(2e_4+e_5)-16ae_2=a_{12k}/2+2aa_{03k}/5$, the
same formulas apply with $b_{12k}$ replaced throughout by
\[
 b_{12k}+3l\left(b_{03k}+\tfrac12a_{12k}+\tfrac{2a}{5}a_{03k}\right).
\]
It follows that the elimination is unique for every $u>75/32$.
Multiplying the last row of $\mathcal N$ by $\Delta^2$ and taking
the determinant gives $18811699200000K\Delta$. In particular, the
argument does not require division by a focus value. The same
nonsingular derivative gives the analytic reduction by the implicit
function theorem.

\lead{The first nonvanishing order}
For clarity, write $\mu(\varepsilon)$ for the twelve remaining
coefficients and $d(h,a,\mu)$ for the displacement on a fixed
transversal. The identity $d(h,a,0)=0$ holds for all nearby $a$.
For each fixed $h>0$ the displacement is analytic in the parameters.
Consequently, when $\mu_1=\cdots=\mu_{k-1}=0$, the coefficient of
$\varepsilon^k$ in $d(h,\bar a(\varepsilon),\mu(\varepsilon))$ is
\[
 D_\mu d(h,a,0)\mu_k,\qquad \bar a(0)=a .
\]
Indeed, a term containing a positive power of $\bar a-a$ also
contains a factor from $\mu$, and has order at least $k+1$. The
two bordered determinants in \hyperref[mel:6]{Section~\melnum 6} 
show that $D_\mu d(h,a,0)\mu_k$
can vanish identically in $h$ only if $\mu_k=0$. This proves
successively that vanishing of the first $k-1$ Melnikov functions
implies $\mu_1=\cdots=\mu_{k-1}=0$.

\vspace{0.10in} 
\msect{4}{The perturbation terms and the first-order focus values}
After the six eliminations in the centered coordinates, the
perturbation terms at order $k$ are given by
\[
\begin{aligned}
 p_k={}&a_{10k}\bar u+a_{01k}\bar v
       +a_{20k}\bar u^2+a_{11k}\bar u\bar v,\\
 q_k={}&b_{10k}\bar u+b_{01k}\bar v
       +b_{20k}\bar u^2+b_{11k}\bar u\bar v+b_{02k}\bar v^2\\
       &+b_{30k}\bar u^3+b_{21k}\bar u^2\bar v+b_{03k}\bar v^3 .
\end{aligned}
\]
We now give the reduction when the coefficients are taken in the
normalized system. Substituting $\bar u=x$, $\bar v=lx+my$ gives
\[
 \widehat p_k=\frac{\Delta^2}{\omega}p_k(x,lx+my),\qquad
 \widehat q_k=\frac{\Delta^2}{m\omega}(q_k-lp_k)(x,lx+my).
\]
In particular, before the fifth elimination the terms
$b_{12k}\bar u\bar v^2+b_{03k}\bar v^3$ in $q_k$ give
\[
 [xy^2]\widehat q_k=
 \frac{\Delta^2m}{\omega}(b_{12k}+3lb_{03k}).
\]
Thus, in order to eliminate $xy^2$ in $\widehat q_k$, we use the
fifth equation in the form given in
\hyperref[mel:3]{Section~\melnum 3}. All the other eliminations
remain unchanged. Conversely, the perturbation in the centered
coordinates is obtained from
\[
 \binom{p_k}{q_k}(\bar u,\bar v)
 =\frac{\omega}{\Delta^2}
 \begin{pmatrix}1&0\\l&m\end{pmatrix}
 \binom{\widehat p_k}{\widehat q_k}
 \left(\bar u,\frac{\bar v-l\bar u}{m}\right).
\]

As in Section~2.2, we use $a_{ijk}$ and $b_{ijk}$ for the coefficients
in the normalized system. At first order, putting $b_{011}=-a_{101}$
gives
\[
\begin{aligned}
 \widehat p_1={}&a_{101}x+a_{011}y+a_{201}x^2+a_{111}xy,\\
 \widehat q_1={}&b_{101}x-a_{101}y+b_{201}x^2+b_{111}xy+b_{021}y^2\\
 &+b_{301}x^3+b_{211}x^2y+b_{031}y^3.
\end{aligned}
\]
The first-order focus values $v_{1,j}$, $j=1,\ldots,12$, are
linear in these eleven coefficients. For example, the contribution
of the cubic terms to $v_{1,1}$ is
\[
 b_{301}\av{x^3y}+b_{211}\av{x^2y^2}+b_{031}\av{y^4}
 =\tfrac18(b_{211}+3b_{031}),
\]
where the average is taken on $x^2+y^2=1$. Thus the first equation
$v_{1,1}=0$ can be solved for $b_{031}$. We give the factors for
all twelve equations below.

\vspace{0.10in} 
\msect{5}{The polynomial quantities and the constants in the elimination}
Put $u=U=a^2$, $K=J_1=8u+25$ and $L=4u-5$, as in Section~2.
For the computation of $V_{1,j}$ in Maple, the eleven coefficients
are taken in the following order,
\[
 b_{031},b_{211},b_{301},b_{021},b_{111},b_{201},
 b_{101},a_{111},a_{201},a_{011},a_{101}.
\]
The factors in the original expressions for the twelve first-order
focus values are given by
\[
\begin{aligned}
 v_{1,1}&=-\frac{V_{1,1}}{921600\,a^2L^2K^2P\sqrt{K\Delta P}},\\
 v_{1,2}&=\frac{\Delta^2 V_{1,2}}
 {1274019840000\,a^4L^5K^4P^2\sqrt{K\Delta P}},\\
 v_{1,j}&=\frac{(-1)^j\Delta^{2j-2}V_{1,j}}
 {N_j a^{4j-4}L^{4j-3}K^{2j}P^j\sqrt{K\Delta P}},
 \qquad 3\le j\le12 .
\end{aligned}
\]
For convenience, write $N_j=2^{p_j}3^{q_j}5^{r_j}$, including
$N_1=921600$ and $N_2=1274019840000$. Then
\begin{center}
\begin{tabular}{@{}c|rrrrrrrrrrrr@{}}
\toprule
$j$&1&2&3&4&5&6&7&8&9&10&11&12\\
\midrule
$p_j$&12&23&38&50&65&79&94&104&121&135&150&162\\
$q_j$&2&5&8&11&15&18&22&27&30&34&38&42\\
$r_j$&2&4&5&8&12&14&16&19&22&25&27&29\\
\bottomrule
\end{tabular}
\end{center}
The coefficients in columns $1,2,5,9,11$ of the twelve linear
forms $V_{1,j}$ contain the factor $\sqrt{K\Delta P}$, and those
in the other six columns contain the factor $\sqrt5$.
For example,
\[
 [b_{031}]V_{1,1}=-345600\,a^2L^2K^2P\sqrt{K\Delta P},
 \qquad [b_{031}]v_{1,1}=\tfrac38 .
\]
Removing the above column factors gives a $12\times11$ polynomial
matrix $Z$ in $u$. In the source file, each line beginning with
\texttt{\# Vrow} gives the row and column indices of an entry of
$Z$, followed by its integer coefficients in ascending powers of $u$.

Solving $v_{1,1}=\cdots=v_{1,10}=0$ for the first ten coefficients
and substituting the solution into $V_{1,11}$ and $V_{1,12}$ gives
the expressions in Section~2.2, where
\begingroup\small
\begin{align*}
K_1 &=2^{154}3^{38}5^{28}7^2\cdot13\cdot19,\\
K_2&=2^{166}3^{42}5^{30}7^2\cdot19,\\
K_3&=9058973/(10^{49}K_0),\\
K_0&=478177\cdot10^{150}\\
&\quad+206377691919761128767625251383\cdot10^{120}\\
&\quad+518992573440321150325731184623\cdot10^{90}\\
&\quad+584582642428822066228606589852\cdot10^{60}\\
&\quad+865651010855589282308281594112\cdot10^{30}\\
&\quad+503278566942696293755070185472.
\end{align*}
\endgroup

\vspace{0.10in} 
\msect{6}{The three Melnikov polynomials and their zeros}
Let $Z_{10}$ be the leading $10\times10$ submatrix of $Z$ and
let $Z_j$ consist of the first ten rows of $Z$ and row $j$, with all
eleven columns retained, $j=11,12$. Restoring the factors in
\hyperref[mel:5]{Section~\melnum 5} gives
\[
 \det A_{10}=\frac{-125\Delta^{90}\det Z_{10}}
 {N_1\cdots N_{10}\,u^{91}L^{191}K^{110}P^{55}(K\Delta P)^3}.
\]
When $\det A_{10}\ne0$, the solution of the first ten equations
yields
\[
 V_{1,j}=a_{101}\sqrt{K\Delta P}\,\frac{\det Z_j}{\det Z_{10}},
 \qquad j=11,12 .
\]
Since $\sqrt{K\Delta P}=\omega/\sqrt{720}$, factoring the three
determinants gives
\[
\begin{aligned}
 V_{1,11}&=-K_1a_{101}a^{30}L^{32}K^{10}\Delta^{12}P^{10}
          \frac{\omega}{\sqrt{720}}\,\frac{\mathcal F_1}{\mathcal F_3},\\
 V_{1,12}&=-K_2a_{101}a^{32}L^{33}K^{10}\Delta^{12}P^{10}
          \frac{\omega}{\sqrt{720}}\,\frac{\mathcal F_2}{\mathcal F_3},\\
 \det A_{10}&=\frac{K_3\Delta^{137}}{a^{54}L^{55}K^{63}P^{11}}\,\mathcal F_3.
\end{aligned}
\]
The polynomials $\mathcal F_1,\mathcal F_2$ and $\mathcal F_3$ are
given in Tables~\melnum 1--\melnum 3. Further, we have
\[
 \det\mathcal K_{11}=\mathcal C_1\mathcal C_3\mathcal F_1,\qquad
 \det\mathcal K_{12}=\mathcal C_2\mathcal C_3\mathcal F_2.
\]
These two identities hold also at the zeros of $\mathcal F_3$.
The Euclidean algorithm gives
\[
 \gcd(\mathcal F_1,\mathcal F_1')=
 \gcd(\mathcal F_1,\mathcal F_2)=
 \gcd(\mathcal F_1,\mathcal F_3)=1 .
\]
In particular, even when $\det A_{10}=0$, $\det\mathcal K_{11}\ne0$.
For the Sturm sequence take $\mathcal F_1,\mathcal F_1'$ and the negative
remainder at each successive division. Omitting zeros in counting
sign changes gives
\[
 \begin{array}{c|rrrrrrrr}
 u&75/32&4&5&55&56&244&245&+\infty\\ \hline
 \text{Sign changes}&12&12&11&11&10&10&9&9.
 \end{array}
\]
Thus, the three admissible positive values of $a$ are approximately
$2.0199250859$, $7.4443692171$ and $15.6263104831$.
\lead{Verification}
With Python~3.12 and \texttt{python-flint}~0.9.0, run
\cmd{python3 -x \char34\jobname.tex\char34{} -{}-melnikov}
The program verifies the first-order focus values and computes
the three determinants. It checks all 94 coefficients in
Tables~\melnum 1--\melnum 3, the three greatest common divisors
and the numbers of sign variations.

\vspace{0.10in} 
\lead{Details of the verification}
For completeness, we show how to check the linear forms obtained
by Maple directly from the cubic system. In the first-order
perturbation in \hyperref[mel:4]{Section~\melnum 4}, the linear
part has zero trace. Putting
\[
 \sigma^2=(1+\varepsilon a_{011})(1-\varepsilon b_{101})
              -\varepsilon^2 a_{101}^2,\qquad \sigma>0,
\]
we make the change
\[
 x=x_1,\qquad y=\frac{\sigma y_1-\varepsilon a_{101}x_1}
                          {1+\varepsilon a_{011}},\qquad t_2=\sigma t_1 .
\]
The linear part becomes $(y_1,-x_1)$. Compute $H_n$ as in
Lemma~1, retaining the terms of orders zero and one in
$\varepsilon$. At degree $n$ the coefficient of
$x_1^{n-j}y_1^j$ in $(y_1\partial_{x_1}-x_1\partial_{y_1})H_n$
is
\[
 (n-j+1)h_{j-1}-(j+1)h_{j+1},
\]
where $h_j$ denotes the coefficient of $x_1^{n-j}y_1^j$ in $H_n$,
with $h_{-1}=h_{n+1}=0$. For even $n$ we use the zero average of
$H_n$ on the unit circle to determine the remaining coefficient.
Thus, the same linear equations determine $H_n$ and its first
variation. The even degrees $4,6,\ldots,26$ give twelve linear
forms in the eleven perturbation coefficients.

At each step we subtract the corresponding $v_{1,j}$ of
\hyperref[mel:5]{Section~\melnum 5} from the first variation
just computed. The difference is zero for $j=1$. For
$j=2,\ldots,12$, it is a linear combination of
$v_{1,1},\ldots,v_{1,j-1}$. To check this assertion, write the
coefficients of the difference as a row and solve for its
multipliers of the preceding rows. Multiply out and compare the
eleven entries. Consequently, when the preceding focus values
vanish, the next focus value is precisely the one given above.

To carry out the calculation with polynomials in $u$, the program
uses a spatial dilation of factor $\Lambda=uL^2K\omega$. In the
$j$th row it multiplies the column corresponding to $x^i y^s$
in component $h+1$, $h=0,1$, by
\[
 \Lambda^{2j+1-i-s}\omega^{((i+h)\bmod 2)-1}.
\]
Indeed, the focus value of order $j$ acquires the factor
$\Lambda^{2j}$, and an increment of degree $i+s$ acquires the
factor $\Lambda^{i+s-1}$. The remaining powers of $\omega$ are
removed using $\omega^2=720K\Delta P$. The program checks the
row identities by polynomial multiplication. All the scaling
factors are nonzero for $u>75/32$.

To evaluate the determinants, at step $k$ replace each remaining
entry by
\[
 z_{ij}^{(k)}=\frac{z_{kk}^{(k-1)}z_{ij}^{(k-1)}
                   -z_{ik}^{(k-1)}z_{kj}^{(k-1)}}{d},
 \qquad i,j>k,
\]
where $d=1$ at the first step and is the preceding pivot thereafter.
Every division is exact. Each row interchange changes the sign of
the determinant.

\vspace{0.10in} 
\msect{7}{Center conditions and local cyclicity of the Darboux family}
The calculation of the two bordered determinants also enables us to
determine the cyclicity of each individual center in the full cubic
family. Here the parameters of a nearby cubic system are allowed to
vary independently.

\lead{Center conditions}
Translate the equilibrium and apply the six reductions in Section~2.1.
The remaining parameters are the adjusted $a$, the trace and eleven
other coefficients. Normalize the linear part as in Lemma~1 of the
paper. The real part $\lambda$ in the normalized system has a nonzero
derivative with respect to the trace at trace zero. Let
$W_0=\lambda,W_1,\ldots,W_m$ be the quantities in the proof of that
lemma. At $\lambda=0$, the first variations of the $W_j$
satisfy the successive equations of
\hyperref[mel:5]{Section~\melnum 5}. The two determinants required
for the rank calculation are
\[
 \det\mathcal K_{11}=\mathcal C_1\mathcal C_3\mathcal F_1,\qquad
 \det\mathcal K_{12}=\mathcal C_2\mathcal C_3\mathcal F_2 .
\]
If $\mathcal F_1(a^2)\ne0$, the first eleven rows have rank eleven.
If $\mathcal F_1(a^2)=0$, then $\mathcal F_3(a^2)\ne0$, so the
first ten rows are independent and row eleven is a linear
combination of them. Since $\mathcal F_2(a^2)\ne0$, row twelve
and the first ten rows have rank eleven. Adding multiples of the
preceding rows to row twelve preserves this rank.
Accordingly put $m=11$ in the first case and $m=12$ in the second.
In either case,
\[
 a,\quad W_0,W_1,\ldots,W_{10},W_m
\]
form local coordinates. For each nearby $a$ the unperturbed system
makes all twelve displayed $W$'s zero. By local uniqueness in the
implicit function theorem, their simultaneous vanishing is equivalent
to the vanishing of all perturbation coefficients after reduction.
Conversely, a center has zero trace and all its focus values vanish.
This gives the necessary and sufficient local center conditions.
In particular, when $m=12$, $W_{11}$ also vanishes on this center set.

\lead{Attainment}
When $m=11$, fix $a$, set $W_0=\cdots=W_{10}=0$ and choose
$W_{11}$ arbitrarily small and nonzero. Lemma~1 gives eleven small
limit cycles. When $m=12$, put $a_{101}=s$ and
$\boldsymbol\beta=s z$ in the zero-trace family of Section~2.2.
The first eleven equations, divided by $s$, extend analytically
to $s=0$. At $s=0$ solve the first ten linear equations for $z$.
The determinant for these equations is a nonzero multiple of
$\mathcal F_3(a_0^2)$, and the remaining equation has a simple zero
at $a_0$ by the factorization in \hyperref[mel:6]{Section~\melnum 6}.
Hence the Jacobian in $(z,a)$ is nonsingular. On the resulting branch,
$W_{12}/s$ has a nonzero limit since
$\mathcal F_2(a_0^2)\mathcal F_3(a_0^2)\ne0$.
For $s\ne0$ the Jacobian of the undivided equations in $(z,a)$
is $s^{11}$ times that of the divided equations, and
$(z,a)\mapsto(s z,a)$ is nonsingular. The trace supplies the
remaining parameter. Hence Lemma~1 gives twelve
small limit cycles. In both cases the weak focus and the cycles
can be chosen arbitrarily close to the given center.

\vspace{0.10in} 
\msect{8}{The upper bound for the local cyclicity}
We give the details since a bound on the zeros of the first
nonvanishing Melnikov function alone would not prove this assertion
for independently varying coefficients. Let $\mu$ denote the local
parameters above. On a signed transversal write the return map as
$\Pi_\mu(r)$ and put $D_\mu(r)=\Pi_\mu(r)-r$. In polar coordinates
with increasing angle $\phi=-\theta$, the signed radial solution
has the form $r b(\phi,r,\mu)$, with $b$ analytic. At the given
center $\mu_0$, $b(\phi,0,\mu_0)=1$. The angular velocity
$\Omega=\dot\phi$ is positive and equals one there at $r=0$.

Let $H$ be the polynomial through degree $2m+2$ constructed in
Lemma~1, and write $h(r,\mu)=H(r,0;\mu)$. Then
\[
 h(\Pi_\mu(r),\mu)-h(r,\mu)
 =D_\mu(r)\int_0^1 h_r(r+tD_\mu(r),\mu)\,\dd t
 =rB(r,\mu)D_\mu(r),
\]
where $B$ is analytic and $B(0,\mu_0)=2$. Integrating $\dot H$
over one revolution and dividing by $r^2 B$ gives
\[
 \frac{D_\mu(r)}r=\sum_{j=0}^m W_j r^{2j}\widetilde U_j(r,\mu)
                  +r^{2m+1}S(r,\mu),\qquad
 \widetilde U_j=\frac{2}{B}\int_0^{2\pi}\frac{b^{2j+2}}{\Omega}\,\dd\phi .
\]
The remainder $S$ is analytic, since the omitted terms in $\dot H$
have degree at least $2m+3$. On the center set $S=0$, by the preceding
subsection. In the coordinates $x=(W_0,\ldots,W_{10},W_m)$ and $a$,
\[
 S(r,x,a)=\sum_i x_i\int_0^1\partial_{x_i}S(r,tx,a)\,\dd t.
\]
Absorb these terms into the corresponding summands. Since
$2m+1-2j\ge1$, the resulting functions $U_j$ still satisfy
$U_j(0,\mu_0)=2\pi$. Put $f_j=r^{2j}U_j$. For $k=0,1,\ldots,m$,
\[
 \operatorname{Wr}(f_0,\ldots,f_k)=
 r^{k(k+1)/2}\left[\prod_{j=0}^kU_j(0,\mu)
                    \prod_{0\le i<j\le k}(2j-2i)+O(r)\right].
\]
This follows by factoring the powers of $r$ and evaluating the
Vandermonde determinant at $0,2,\ldots,2k$. All these Wronskians are
nonzero on a common interval $0<r<r_0$ for nearby parameters. Dividing
by $f_0$ and differentiating gives successive Wronskians
$\operatorname{Wr}(f_0,\ldots,f_k)/f_0^{k+1}$ for the functions
$(f_j/f_0)'$, $1\le j\le k$. Induction and Rolle's theorem give at
most $m$ positive zeros, counted with multiplicity, unless the
displacement vanishes identically. Thus the cyclicity is eleven at
the ordinary centers and twelve at the three exceptional positive
values of $a$ and their negatives.

\clearpage
\phantomsection\label{coeff:1}
\addcontentsline{toc}{subsection}{Table \melnum 1. Coefficients of 
the polynomial}
\noindent{\large\bfseries Table \melnum 1.\enspace Coefficients 
of $\mathcal F_{1}(u)$}\par
\medskip
\noindent With $u=a^2$, write
$\mathcal F_{1}(u)=F_{31}(a)=\sum_{j=0}^{26} c_j u^j$.
The numerator and denominator of each $c_j$ are given below.
\begin{center}
\begingroup
\fontsize{8.05}{10.5}\selectfont
\renewcommand{\arraystretch}{1.43}
\begin{tabular}{@{}r@{\hspace{1.05em}}r@{\hspace{1.35em}}r@{}}
\toprule
$j$&\multicolumn{1}{c}{Numerator of $c_j$}&\multicolumn{1}{c@{}}
{Denominator of $c_j$}\\
\midrule
\mrat{1}{0}{-6641108029952768765569085330070167137276939683943055570125579833984375}{302231454903657293676544}
\mrat{1}{1}{-120902616645152499727691279661925752150591506506316363811492919921875}{295147905179352825856}
\mrat{1}{2}{-51347944774510356671385745541771817633276441483758389949798583984375}{18446744073709551616}
\mrat{1}{3}{-10907843491764222784369715798718827967621051357127726078033447265625}{1152921504606846976}
\mrat{1}{4}{-1392720382042689388626305375788253537783790961839258670806884765625}{72057594037927936}
\mrat{1}{5}{-7301053088429557753325367797887383441864349879324436187744140625}{281474976710656}
\mrat{1}{6}{-834793107195537567694252283677102759177903644740581512451171875}{35184372088832}
\mrat{1}{7}{-16250392011965952848377341255043775151892863214015960693359375}{1099511627776}
\mrat{1}{8}{-410853279732262501367963542595769453933392465114593505859375}{68719476736}
\mrat{1}{9}{-704195633244279596986967502655697730006158351898193359375}{536870912}
\mrat{1}{10}{284999570580602343108427299249127665312290191650390625}{50331648}
\mrat{1}{11}{107567819827193027781148287212115671421527862548828125}{1179648}
\mrat{1}{12}{4125233345223780686551133296904906654521942138671875}{165888}
\mrat{1}{13}{908740714146641997798947934773427473907470703125}{324}
\mrat{1}{14}{22984024317894706571442263665320020922851562500}{243}
\mrat{1}{15}{-2596904471315354305194736912364454250000000000}{2187}
\mrat{1}{16}{171684034961379014743720051976420800000000000}{243}
\mrat{1}{17}{376899976798232659047065576520743321600000000}{6561}
\mrat{1}{18}{70235227993601155933776510850258960384000000}{59049}
\mrat{1}{19}{1635541261270023148372887981613624852480000}{59049}
\mrat{1}{20}{-86756528992167810184858626362595239526400}{177147}
\mrat{1}{21}{-6732806604930966441039914753995927715840}{531441}
\mrat{1}{22}{-115507069376852987648285501307291172864}{39858075}
\mrat{1}{23}{-144491654217902126140674110413441335296}{199290375}
\mrat{1}{24}{631565347915542732579532606804066304}{332150625}
\mrat{1}{25}{819686924091392323696339765486944256}{124556484375}
\mrat{1}{26}{1000026716592044048191270590349312}{124556484375}
\bottomrule
\end{tabular}
\endgroup
\end{center}
\noindent The three roots on $u>75/32$ are isolated in $(4,5)$, 
$(55,56)$ and $(244,245)$.

\clearpage
\phantomsection\label{coeff:2}
\addcontentsline{toc}{subsection}{Table \melnum 2. Coefficients 
of the polynomial}
\noindent{\large\bfseries Table \melnum 2.\enspace Coefficients 
of $\mathcal F_{2}(u)$}\par
\medskip
\noindent With $u=a^2$, write
$\mathcal F_{2}(u)=F_{32}(a)=\sum_{j=0}^{33} c_j u^j$.
The numerator and denominator of each $c_j$ are given below.
\begin{center}
\begingroup
\fontsize{7.25}{10.1}\selectfont
\renewcommand{\arraystretch}{1.36}
\begin{tabular}{@{}r@{\hspace{1.05em}}r@{\hspace{1.35em}}r@{}}
\toprule
$j$&\multicolumn{1}{c}{Numerator of $c_j$}&\multicolumn{1}{c@{}}
{Denominator of $c_j$}\\
\midrule
\mrat{2}{0}{341459314235364526862512053347845995876592650741798706803820095956325531005859375}{618970019642690137449562112}
\mrat{2}{1}{-3928798540956683603865726163827286688006574670861681397582287900149822235107421875}{38685626227668133590597632}
\mrat{2}{2}{-9278618885203336290965302082672859519981102111803039633741718716919422149658203125}{4835703278458516698824704}
\mrat{2}{3}{-14619852069348093811561760308887976067989345860892882456028019078075885772705078125}{1208925819614629174706176}
\mrat{2}{4}{-10517418339169072658281117260237305664446979541714023298482061363756656646728515625}{302231454903657293676544}
\mrat{2}{5}{-30759339192605941087292459791259656325044229693090301225311122834682464599609375}{590295810358705651712}
\mrat{2}{6}{-9872142202266738724544947588328934558180174750800733818323351442813873291015625}{295147905179352825856}
\mrat{2}{7}{42329477774405611120670414032163925242228041885811762767843902111053466796875}{2305843009213693952}
\mrat{2}{8}{4154323473408135675207380714496250685227393743325475952588021755218505859375}{72057594037927936}
\mrat{2}{9}{7253324110342472446370228429078979222726981398995849303901195526123046875}{140737488355328}
\mrat{2}{10}{1237239683429339123586281174037416881980503446010383777320384979248046875}{70368744177664}
\mrat{2}{11}{-26822982831292963241441867136595001776015586686010472476482391357421875}{3298534883328}
\mrat{2}{12}{-24407664203960220715836313385831611983950578039440028369426727294921875}{1855425871872}
\mrat{2}{13}{-165847643941527398290474279300538694341911125097103416919708251953125}{21743271936}
\mrat{2}{14}{-119160273116346012695267181435439155038386739708407461643218994140625}{48922361856}
\mrat{2}{15}{-130186402720436765803617626328118926015126601205780506134033203125}{382205952}
\mrat{2}{16}{629691266428426884575305752253104611762725698597240447998046875}{11943936}
\mrat{2}{17}{89140128376927347670942144404721861811295305640422821044921875}{2519424}
\mrat{2}{18}{10919491620426678750599007836144315153629494616546630859375}{1458}
\mrat{2}{19}{47240009367317348656168824744785223517153830430859375000000}{59049}
\mrat{2}{20}{21292488896396114083846506545169895680528187655000000000000}{531441}
\mrat{2}{21}{582678688158772734164733109697559543385741982720000000000}{531441}
\mrat{2}{22}{87437962180467579496457634960502924312130761523200000000}{531441}
\mrat{2}{23}{83853150271215686752220226312264946195301195055104000000}{4782969}
\mrat{2}{24}{10429634905075021491277172839820714249329922183004160000}{14348907}
\mrat{2}{25}{70992038737144757058356540939663171263951096564940800}{4782969}
\mrat{2}{26}{5772105063198199391608064251261116917800389025202176}{43046721}
\mrat{2}{27}{-7011943597709914198500295736221723652294678493003776}{1076168025}
\mrat{2}{28}{-195263677424322371708861552414779290555435959975936}{1793613375}
\mrat{2}{29}{-21256591905213042405396221854632976200299114921984}{134521003125}
\mrat{2}{30}{-19624689786663606432543732667761814026010216103936}{3363025078125}
\mrat{2}{31}{98115617017701347629012133322377101678229848064}{5605041796875}
\mrat{2}{32}{4871211304076925410039730660578079195954937856}{84075626953125}
\mrat{2}{33}{5801794936047356569857584023552864689324032}{84075626953125}
\bottomrule
\end{tabular}
\endgroup
\end{center}
\noindent At each of the three admissible zeros of $\mathcal F_1$, we have
$\mathcal F_2\ne0$.

\clearpage
\phantomsection\label{coeff:3}
\addcontentsline{toc}{subsection}{Table \melnum 3. Coefficients of the polynomial}
\noindent{\large\bfseries Table \melnum 3.\enspace Coefficients of $\mathcal F_{3}(u)$}\par
\medskip
\noindent Write $\mathcal F_{3}(u)=\sum_{j=0}^{32}c_j u^j$ with $u=a^2$.
Each row gives one exact signed integer in ascending order of $j$.
\begin{center}
\begingroup
\fontsize{7.85}{10.15}\selectfont
\renewcommand{\arraystretch}{1.38}
\begin{tabular}{@{}r@{\hspace{1.1em}}r@{}}
\toprule
$j$&$c_j$\\
\midrule
\mcoef{3}{0}{24889269855349504884217332135580409682258056898651078781004031270640552975237369537353515625}
\mcoef{3}{1}{1029807352451822635454161290967771713113683644677737887007662465066459844820201396942138671875}
\mcoef{3}{2}{-2014053090320635307493896177766254837400156444601968140917236382847477216273546218872070312500}
\mcoef{3}{3}{-61377547807873960339629290862402642991984760930167358645448416609724517911672592163085937500000}
\mcoef{3}{4}{-120297309451033905943877817153745259804194726017263492958136339439079165458679199218750000000000}
\mcoef{3}{5}{336515134987215171716527512727553926054379761745798766392399556934833526611328125000000000000000}
\mcoef{3}{6}{734517647615834872277478383097608118403394160831506962953507900238037109375000000000000000000000}
\mcoef{3}{7}{163403966309794854095739151534746032616562134217884577640533447265625000000000000000000000000000}
\mcoef{3}{8}{-476504806003414188550880872675947387068646780942508649285888671875000000000000000000000000000000}
\mcoef{3}{9}{-253787796562348630432166356884766444867406736289458042946875000000000000000000000000000000000000}
\mcoef{3}{10}{140134284318042545104521419915615556564194326039748084040000000000000000000000000000000000000000}
\mcoef{3}{11}{116921310294062755800959899125468215068309858629875301319680000000000000000000000000000000000000}
\mcoef{3}{12}{-5087750528639827021867792255628338835224971703964961423360000000000000000000000000000000000000}
\mcoef{3}{13}{-18397654426621477541261062950152110099185742373921811031130112000000000000000000000000000000000}
\mcoef{3}{14}{-2132625359981059537739819680692838963363603951768929443575234560000000000000000000000000000000}
\mcoef{3}{15}{936228316984234357033834683784482337739516936995642444411935129600000000000000000000000000000}
\mcoef{3}{16}{144176360740513198861939019108397351853357476688838261076079411200000000000000000000000000000}
\mcoef{3}{17}{-21676945253896956523095829540675758293575314344134634174012027043840000000000000000000000000}
\mcoef{3}{18}{-2792956957480248357046139960228293863672132530588864939975663576678400000000000000000000000}
\mcoef{3}{19}{457582650891059342204040928307636336466222836891766559322835687309312000000000000000000000}
\mcoef{3}{20}{61817558935015357334658610524947518349717022684755583685007361410334720000000000000000000}
\mcoef{3}{21}{4205271951327224344562105927157764439877462662066509268703804317184819200000000000000000}
\mcoef{3}{22}{323933034216084480740610042571902822880251272111402531910155350774382592000000000000000}
\mcoef{3}{23}{7738085647768574364327274576014890377627595775611468672641770245157027840000000000000}
\mcoef{3}{24}{-866210136734712597828378019009085524838748995384308461450569769749053440000000000000}
\mcoef{3}{25}{-12843666362824555328019082470224557368028866973734125778940140242075648000000000000}
\mcoef{3}{26}{214408341916897170727886010890776533710367418797329845095583611427697459200000000}
\mcoef{3}{27}{-2646825407820624182047731713047396306540545616214494133318607379976159232000000}
\mcoef{3}{28}{-77489866771032586362757457661268167645587098392260929716540453351430553600000}
\mcoef{3}{29}{-217777739326150308326442939762077264229549704740231660007011138635038720000}
\mcoef{3}{30}{74673923217969256025886961174056934681513567619625316502406765006028800}
\mcoef{3}{31}{-3075634617590110204328116111311520678704297702342032887594226307563520}
\mcoef{3}{32}{40627541371462629634973228063366965869574286925804432392334606336}
\bottomrule
\end{tabular}
\endgroup
\end{center}
\noindent This polynomial is obtained from $A_{10}$. Its relative primality to $\mathcal F_1$ justifies solving the first ten equations at the three exceptional values of $u$.

\clearpage
\setcounter{equation}{0}
\renewcommand{\theequation}{B.\arabic{equation}}
\renewcommand{\theHequation}{appB.\arabic{equation}}
\fontsize{10.95}{13.55}\selectfont
\majorpart{part:focus}{Appendix B. The focus value method}
\focussect{1}{Computation of thirteen small-amplitude limit cycles}
We now give the details of the
computer-assisted verification of the weak focus of order thirteen.
The calculation can be repeated directly from the twelve decimal
values given in the paper. We also give the computation leading to
these values, starting from the three values of $a^2$.

\lead{Verification using the printed values}
The programs and their output are included in the source of this
document, after the end of the typeset text. With Python~3.12 and
\texttt{python-flint}~0.9.0, run the following command in the
directory containing this file, leaving assertions enabled.
\cmd{python3 -x \char34\jobname.tex\char34{} -{}-check}
No additional data files are required. The program first checks
the formula for $v_1$ and its partial derivative with respect to
$b_{031}$. It then prints all thirteen focus values at $Z^{(0)}$,
computes the rational vector $c$ and verifies the inequalities in
\hyperref[focus:3]{Section~\focnum 3}. Only after this verification are the twelve integer
numerators of $c$ compared with those stored in \texttt{MIDPOINT}.
The corresponding output consists of 49 lines.

\lead{Computation starting from the three roots}
To repeat the calculation of the initial directions, the search for
a nonzero solution of the twelve equations, the local interval test
and the determination of the equivalent cubic systems, run
\cmd{python3 -x \char34\jobname.tex\char34{} -{}-all}
The options below refer to the thirteen-cycle calculation.
The line numbers refer to the 512 lines of output for \opt{all}
included in the source.
\begin{center}\small
\begin{tabularx}{\linewidth}{@{}lXr@{}}
\toprule
Option & Calculation & Lines\\
\midrule
\opt{start} & Three initial directions and the first approximation & 1--37\\
\opt{search} & Two searches giving the same $c$, the local test and equivalent systems & 1--329\\
\opt{box} & Local test with the stored $c$ and equivalent systems & 289--329\\
\opt{small} & Both directions from the smallest root and the local tests & 1--37, 289--512\\
\opt{all} & All three starting roots and all the above calculations & 1--512\\
\bottomrule
\end{tabularx}
\end{center}
The two searches starting with $55<u_0<56$ and $244<u_0<245$ give
the same twelve integers. Starting with $4<u_0<5$ gives two further
solutions of the first eleven equations at $u=u_*$. The individual
interval tests do not establish global uniqueness. To verify the
existence of the weak focus, it suffices to use \opt{check}.

\vspace{0.10in} 
\focussect{2}{Determination of the rational vector from the printed values}
Put $b_{011}=0$, $u=a^2$ and $Z=(\m\tr,a)\tr$ as in the paper. We take
$F(Z)=(v_1,\ldots,v_{12})\tr$, with $a$ as the last variable. In particular,
the last column of $DF$ is obtained by differentiating with respect to $a$.
For $Z^{(0)}$ we use the following finite decimals as exact rational numbers.
\begin{center}
\begin{tabular}{@{}cr@{\qquad\qquad}cr@{}}
\toprule
Parameter & Initial value & Parameter & Initial value\\
\midrule
$a_{301}$ & $0.0001113936214$  & $b_{021}$ & $0.005555354502$\\
$a_{211}$ & $0.0000065465458$  & $b_{301}$ & $-0.002243411374$\\
$a_{121}$ & $0.0004834952445$  & $b_{211}$ & $0.032603447236$\\
$b_{101}$ & $0.6353927465255$  & $b_{121}$ & $-0.001867840149$\\
$b_{201}$ & $-0.0002396798154$ & $b_{031}$ & $0.000921773931$\\
$b_{111}$ & $0.1151909885612$  & $a$       & $12.4458400717329$\\
\bottomrule
\end{tabular}
\end{center}
Read the parameters down the left column and then down the right column.
For $0\le k\le9$, solve the twelve equations simultaneously at each step,
\begin{equation}\label{app:step}
 DF(Z^{(k)})\,d^{(k)}=F(Z^{(k)}),\qquad
 Z^{(k+1)}=10^{-145}\left\lfloor 10^{145}
                 \bigl(Z^{(k)}-d^{(k)}\bigr)\right\rfloor .
\end{equation}
Round down towards $-\infty$ in every component, including negative ones. We take $c=Z^{(10)}$. In ball arithmetic with 280 decimal digits
of working precision, each of the 120 scaled enclosures in
\eqref{app:step} lies strictly between two successive integers and has
distance greater than $0.006$ from either of them. Thus every integer is
determined unambiguously. The proof of existence uses the test in
\hyperref[focus:3]{Section~\focnum 3} and requires no assumption on convergence of the iteration.

\lead{Calculation of $F$ and $DF$}
Write $H_n$ in the basis $x^{n-j}y^j$, $0\le j\le n$, and let
$\mathcal L=y\partial_x-x\partial_y$. With $H_1=0$, $H_2=R^2=x^2+y^2$,
put $S_n=\mathcal D_2H_{n-1}+\mathcal D_3H_{n-2}$, using the normalized
coefficients given in the paper. For odd $n$ solve $\mathcal LH_n=-S_n$.
For $n=2j+2$ solve
\begin{equation}\label{app:matrix}
 \begin{pmatrix}\mathcal L&-2R^n\\ \av{\cdot}&0\end{pmatrix}
 \binom{H_n}{v_j}=\binom{-S_n}{0}.
\end{equation}
Here $\av{\cdot}$ is the average on the unit circle. The last row fixes
the radial term in $H_n$. Taking the average of the first row gives
$2v_j=\av{S_n}$.

More explicitly, in the block $\mathcal L$ the column for $x^{n-i}y^i$ has entries $-i$ and
$n-i$ in rows $i-1$ and $i+1$, counting from zero and omitting rows
outside the range $0,\ldots,n$. The odd powers of $y$ have zero mean.
For $0\le k\le n/2$ in even degree we use
\[
 \av{x^{n-2k}y^{2k}}=
 \frac{\binom{n-2k}{n/2-k}\binom{2k}{k}}{2^n\binom{n/2}{k}}.
\]
The coefficient matrices are constant. We invert them over $\mathbb Q$
once for $3\le n\le28$. Differentiating the right-hand sides gives
twelve further columns. Multiplying all thirteen columns by the same
inverse gives the coefficients and their first derivatives. In this way
we obtain $DF$ through degree~26 and $v_{13}$ in degree~28.

\vspace{0.10in} 
\focussect{3}{Verification of the weak focus}
Let $\rho=10^{-96}$ and $X=c+[-\rho,\rho]^{12}$. Throughout $X$ we have
$a>0$, $32a^2>75$ and $1-b_{101}>0.36$. Thus both square roots in the
normalized system are positive. Let $J(X)$ be an interval enclosure of
$DF$ on $X$. If $M$ is the midpoint of $J(X)$, take $Y$ to be the
midpoint of an interval enclosure of $M^{-1}$. All vector norms below
are maximum norms, with the corresponding maximum row sum norm for matrices.

\lead{Existence and uniqueness in $X$}
With $\eta=\|I-YJ(X)\|_\infty$ and $\gamma=\|YF(c)\|_\infty$, the
following strict upper bounds are obtained. For an interval matrix we
use the upper bound for the absolute value of each entry in taking the
row sums.
\begin{center}
\begin{tabular}{@{}lccc@{}}
\toprule
Starting data & $\eta$ & $\gamma$ & $\eta+\gamma/\rho$\\
\midrule
Printed decimals & $1.27\times 10^{-59}$ & $9.85\times 10^{-146}$ & $9.85\times 10^{-50}$\\
Stored integers  & $1.37\times 10^{-55}$ & $9.85\times 10^{-146}$ & $9.85\times 10^{-50}$\\
\bottomrule
\end{tabular}
\end{center}
The two evaluations of the recurrence use different orders of interval
operations and hence give different enclosure widths. The symbol
\texttt{beta} in the output of \opt{box} denotes
$\gamma$ here. The coefficient $\beta$ used in finding the initial
direction at a Melnikov root has a different meaning.

For $Z\in X$, the mean value inequality gives
\[
 \|Z-YF(Z)-c\|_\infty\le\gamma+\eta\rho<\rho.
\]
Since $\eta<1$, the mapping $Z\mapsto Z-YF(Z)$ is a contraction on $X$.
Also $YDF(Z)$ is nonsingular and so is $Y$. It follows that $F$ has
exactly one zero $Z_*$ in $X$, with
$\|Z_*-c\|_\infty\le\gamma/(1-\eta)<10^{-140}$.

\lead{Nondegeneracy}
Let $V=(v_1,\ldots,v_{11})\tr$. Both calculations give the following
bounds throughout $X$,
\begin{equation}\label{app:bounds}
 \begin{aligned}
 3.67\times 10^{-119}&<\det DF<3.69\times 10^{-119},\\
 5.59\times 10^{-97}&<\det D_{\m}V<5.61\times 10^{-97},\\
 -5.79\times 10^{-24}&<v_{13}<-5.78\times 10^{-24}.
 \end{aligned}
\end{equation}
Thus the first twelve focus values vanish at $Z_*$ and the thirteenth
is negative. The twelve equations have full rank there. Also, on $V=0$,
\[
 \left.\frac{\mathrm d v_{12}}{\mathrm d u}\right|_{Z_*}
 =\frac{\det DF(Z_*)}{2a_*\det D_{\m}V(Z_*)}>0 .
\]
Finally, varying $b_{011}$ gives the independent linear
coefficient $W_0$, since $\partial W_0/\partial b_{011}$ is
$1/(2\sqrt{1-b_{101}})$ at $b_{011}=0$. We may thus prescribe $W_0,\ldots,W_{12}$ as in the paper. The scaled
displacement has the limiting polynomial
\[
  2\pi v_{13}(Z_*)\,t\prod_{j=1}^{13}(t^2-j^2).
\]
Its thirteen positive zeros are simple. The $C^1$ estimate in the paper
implies that they persist, giving thirteen small-amplitude hyperbolic
limit cycles. The uniqueness of $Z_*$ proved above is local to $X$.

\vspace{0.10in} 
\focussect{4}{Determination of the initial values for the focus value equations}
We first give the details of computing the two determinants $d_{11}$
and $d_{12}$ in the paper without expanding the nonlinear focus values in all the parameters. In the
unit-frequency system make the dilation $(x,y)=\Lambda(X,Y)$, where
$\Lambda=uL^2K\omega$. For an increment in degree $n=i+j$ put
\[
 \mu_k=\omega^{p_k}\Lambda^{1-n}\widehat\mu_k,\qquad
 p_k=\begin{cases}
 i\bmod 2 &\text{in the first equation},\\
 (i+1)\bmod 2 &\text{in the second equation}.
 \end{cases}
\]
In particular $b_{101}$ is unchanged. Write $T$ for this diagonal
matrix. Retain only the constant and linear terms in the increments
in the recurrence for $H_n$, using $\nu^e=1-eb_{101}/2+O(b_{101}^2)$.
The scaled coefficient of $X^iY^j$ in either equation is a polynomial
in $u$ times the indicated power of $\omega$, to this order.
In $H_n$ the corresponding parity is $i\bmod 2$, and in $S_n$ it is
$(i+1)\bmod 2$, by induction in the recursion. Hence the circle
average has a factor $\omega$, and the rows
\[
 \widetilde L_j=\Lambda^{2j}L_j T/\omega
\]
are polynomial in $u$ over $\mathbb Q$. Since $\det T=\omega^6/\Lambda^{17}$,
the determinants made from these rows are
$\widetilde d_j=\Lambda^{93+2j}d_j/\omega^5$. Fraction-free elimination
and exact division yield, with $B_3=2048u^3+7360u^2-55300u+16875$,
\[
 \begin{aligned}
 \widetilde d_{11}&\propto u^{84}L^{168}K^{98}\Delta^{218}P^{42}
                      (16u+15)B_3\mathcal F_1,\\
 \widetilde d_{12}&\propto -u^{86}L^{171}K^{99}\Delta^{221}P^{42}
                      (16u+15)B_3F_{30}.
 \end{aligned}
\]
Here, the two constants of proportionality are positive.
After exact division by the factors preceding $\mathcal F_1$ in
the first equation, we compare the primitive part of the quotient
with that of the polynomial in Table~\melnum 1. They agree
coefficient by coefficient. For the second equation, we take
$F_{30}$ to be the primitive part with positive leading coefficient.
Replacing the last
row by $e_4\tr$ gives the normalization minor. Its gcd with
$B_3\mathcal F_1$ is one. All these operations are carried out in
rational arithmetic in \texttt{linearized} and \texttt{melnikov}.

\lead{Determination of the first nonzero step}
In \texttt{isolate} we bisect each of $(4,5)$, $(55,56)$ and
$(244,245)$ $510$ times using rational endpoints and the sign of
$\mathcal F_1$. The resulting intervals have width $2^{-510}$. We use
320 decimal digits in the following interval calculations. Set
$\m=0$, compute the first twelve rows $L_j$ by differentiation, form
$\mathcal B$ from $L_1,\ldots,L_{10},e_4\tr$, and solve
$\mathcal B w=e_{11}$ and
$(\lambda_1,\ldots,\lambda_{10},0)\mathcal B=L_{11}$.

For $d=0,1,-1$, substitute $(tw,u_0+td)$ into the focus values,
retaining the terms up to $t^2$. In \texttt{outgoing}, the
coefficient of $t^2$ in $v_{11}-\sum_{i=1}^{10}\lambda_i v_i$
is $T(d)$. Thus, $\beta=T(0)$ and $\alpha=(T(1)-T(-1))/2$.
For $55<u_0<56$ the calculation gives
\[
 \begin{aligned}
  5.5109\times10^{-20}&<\alpha<5.5110\times10^{-20},\\
 -1.9580\times10^{-18}&<\beta<-1.9579\times10^{-18},\\
 -5.3296\times10^{-20}&<L_{12}w<-5.3295\times10^{-20}.
 \end{aligned}
\]
Consequently, for $h=2^{-14}$ the first approximation of $b_{101}$
is $-h\alpha/\beta\simeq1.71795169\times10^{-6}$, while
$v_{12}$ is initially negative. Lines 1--37 of the output give
the corresponding calculations for the three roots and all
eleven components of the selected initial approximation.

\vspace{0.10in} 
\focussect{5}{Intermediate values in the direct verification}
For convenience, we give some intermediate results which can be
used to check the calculation independently of the search.

\lead{The first thirteen focus values}
At the finite decimals $Z^{(0)}$ in \hyperref[focus:2]{Section~\focnum 2}, the recurrence
gives the following values, rounded for display. The column headed
$n$ gives the homogeneous degree at which $v_j$ is obtained.
\begin{center}
\begin{tabular}{@{}rrr@{\qquad\qquad}rrr@{}}
\toprule
$j$ & $n$ & $v_j(Z^{(0)})$ & $j$ & $n$ & $v_j(Z^{(0)})$\\
\midrule
1&4&$ 6.5040680\times10^{-14}$& 8&18&$ 3.0307468\times10^{-14}$\\
2&6&$-2.9512377\times10^{-14}$& 9&20&$-9.6694821\times10^{-14}$\\
3&8&$ 1.8288487\times10^{-14}$&10&22&$ 1.6830931\times10^{-13}$\\
4&10&$-1.3379908\times10^{-14}$&11&24&$ 5.3705293\times10^{-13}$\\
5&12&$ 1.0468650\times10^{-14}$&12&26&$-8.9093007\times10^{-12}$\\
6&14&$-6.6684337\times10^{-15}$&13&28&$ 7.4095042\times10^{-11}$\\
7&16&$-2.9874278\times10^{-15}$&&&\\
\bottomrule
\end{tabular}
\end{center}
Notice that $v_{13}(Z^{(0)})>0$, whereas $v_{13}(Z_*)<0$ by
\eqref{app:bounds}. The sign of the thirteenth focus value must be
determined at a common zero of the first twelve focus values.
The rounded values are used only to start the iteration.

\lead{The ten successive corrections}
For each correction in \eqref{app:step}, the following table gives an
upper bound for $\|d^{(k)}\|_\infty$ and a lower bound for the
distance to the nearest integer, minimized over the twelve scaled
components before taking the integer part.
\begin{center}
\begin{tabular}{@{}rrr@{\qquad}rrr@{}}
\toprule
$k$&Upper bound&Lower bound&$k$&Upper bound&Lower bound\\
\midrule
0&$1.024\times10^{-10}$&0.03372 &5&$7.875\times10^{-16}$&0.02542\\
1&$5.500\times10^{-11}$&0.00743 &6&$3.922\times10^{-22}$&0.04244\\
2&$1.245\times10^{-10}$&0.01286 &7&$3.076\times10^{-34}$&0.09121\\
3&$3.151\times10^{-11}$&0.00699 &8&$5.982\times10^{-59}$&0.00822\\
4&$6.275\times10^{-13}$&0.00755 &9&$7.156\times10^{-108}$&0.01505\\
\bottomrule
\end{tabular}
\end{center}
The output numbers the corrections from $1$ to $10$. Thus the
line numbered $k+1$ corresponds to $d^{(k)}$ in \eqref{app:step}.
Lines 30--41 of the output of \opt{check} give the numerators of
$c=Z^{(10)}$, all with the common denominator $10^{145}$.

\lead{Final verification}
In \texttt{check\_from\_table}, the function \texttt{evaluate}
solves \eqref{app:matrix} and the twelve differentiated equations
simultaneously. The function \texttt{certify} evaluates $F$ at $c$
and encloses its derivative and $v_{13}$ on $X$. In particular,
\[
 \det DF(Z_*)\simeq 3.6785333794\times10^{-119},\qquad
 v_{13}(Z_*)\simeq-5.7878080881\times10^{-24}.
\]
The strict bounds used in the proof are given in \eqref{app:bounds}.
The last comparison of the integers provides a separate check that
the direct calculation and the search yield the same vector $c$.

\vspace{0.20in} 
\endgroup

\end{document}